\documentclass[10pt,leqno]{amsart}

\usepackage{amsmath,amssymb,amsthm,cite,mathrsfs}
\usepackage[colorlinks=true,citecolor=blue,linkcolor=blue]{hyperref}

\usepackage[abbrev]{amsrefs}
\usepackage{graphicx}

\usepackage{mathtools}
\mathtoolsset{showonlyrefs=true}

\usepackage{tikz}

\usepackage[top=30mm, bottom=30mm, left=25mm, right=25mm]{geometry}

\newtheorem{theo}{Theorem}[section]
\newtheorem{lemm}[theo]{Lemma}
\newtheorem{corr}[theo]{Corollary}
\newtheorem{prop}[theo]{Proposition}
\numberwithin{equation}{section}

\theoremstyle{definition}

\newtheorem{rema}[theo]{Remark}

\newcommand{\BN}{\mathbb{N}}
\newcommand{\BP}{\mathbb{P}}

\newcommand{\BR}{\mathbb{R}}
\newcommand{\BS}{\mathbb{S}}

\newcommand{\CD}{\mathcal{D}}

\newcommand{\CF}{\mathcal{F}}

\newcommand{\CS}{\mathcal{S}}

\newcommand{\sP}{\mathsf{P}}

\renewcommand{\sp}{\mathsf{p}}
\newcommand{\sq}{\mathsf{q}}

\newcommand{\pd}{\partial}
\newcommand{\wt}{\widetilde}
\newcommand{\wh}{\widehat}

\newcommand{\dv}{\mathrm{div}\,}

\newcommand{\supp}{\mathrm{supp}\,}
\renewcommand{\d}{\,\mathrm{d}}
\newcommand{\curl}{\mathrm{curl}\,}

\begin{document}
\title[]{
Sharp decay of three-dimensional stationary Navier--Stokes flows
}

\author[]{Keiichi Watanabe}

\address{School of General and Management Studies, Suwa University of Science, 5000-1, Toyohira, Chino, Nagano 391-0292, Japan}


\email{watanabe\_keiichi@rs.sus.ac.jp}


\date{\today}

\begin{abstract}
In this paper, we consider the three-dimensional stationary Navier--Stokes equations in the whole space with an external force of the form $\mathrm{div}\, f$, where $f$ is a given tensor-valued function. If the tensor field $f (x)$ is sufficiently small and satisfies $\lvert f (x) \rvert \lesssim \langle x \rangle^{- \beta}$ for $\beta \ge 2$, we identify the optimal pointwise decay rate of the velocity field, including the logarithmic loss at $\beta = 3$. For $\beta = 2$, we also obtain asymptotic stability in the Lorentz spaces $L_{3, q} (\mathbb{R}^3)$, $3 \le q < \infty$, and in the $L_{3,\infty} (\mathbb{R}^3)$-closure of $C_{c,\sigma}^\infty (\mathbb{R}^3)$ for the endpoint case $q = \infty$.
\end{abstract}

\maketitle

\section{Introduction}
In this paper, we consider the three-dimensional stationary Navier--Stokes equations in $\BR^3$:
\begin{equation}
\label{eq-NS-steady}
\left\{\begin{aligned}
(u \cdot \nabla) u - \Delta u + \nabla \sq & = \dv f & \quad & \text{in $\BR^3$}, \\
\dv u & = 0 & \quad & \text{in $\BR^3$}.
\end{aligned}\right.				
\end{equation}
Here, $u = u (x) = (u_1 (x), u_2 (x), u_3 (x))$ and $\sq = \sq (x)$ denote the unknown velocity field and pressure of the fluid at the point $x = (x_1, x_2, x_3) \in \BR^3$, respectively, while $f = f (x) = (f_{j, k} (x))$ is a given tensor-valued function. 
\par 
Existence, uniqueness, and regularity of solutions to \eqref{eq-NS-steady} have been studied thoroughly since the pioneering work of Leray \cite{Leray} for flows in exterior domains. Since the work of Fujita and Kato \cite{FK64,KF62}, it has been known that scaling-invariant function spaces provide a natural framework for the global well-posedness of the initial-value problem for small data. It is therefore natural to study stability in the same scaling-invariant framework. Motivated by this issue, the well-posedness theory for equation \eqref{eq-NS-steady} was developed in Lebesgue, Morrey, Besov, and Triebel--Lizorkin spaces by Secchi and Chen \cite{S88,Ch93}, Kozono and Yamazaki \cite{KY95}, Kaneko, Kozono, and Shimizu \cite{KKS19}, and Tsurumi \cite{T19}, respectively; see also Cannone and Karch \cite{CK04} for a study in the space of pseudomeasures. In addition, Bjorland, Brandolese, Iftimie, and Schonbek \cite{BBIS11} developed an $L_p$-theory for $3\slash2 < p \le \infty$ and, by explicit examples, showed that stationary solutions need not belong to $L_p$ when $1 \le p \le 3 \slash 2$. 
\par
Despite the aforementioned studies, few results are available on the pointwise decay of solutions to \eqref{eq-NS-steady} at spatial infinity. For sufficiently small tensor fields satisfying $f(x)=O(\lvert x\rvert^{-\beta})$, Theorem~3.1 of \cite{BBIS11}, combined with estimates for the Stokes kernel, yields the corresponding decay rates when $2\le\beta<3$ and when $\beta>3$. At the \textit{critical} exponent $\beta=3$, the Stokes velocity field may contain a term of order $\lvert x\rvert^{-2}\log\lvert x\rvert$ and hence need not belong to the space $\dot E_2$ defined in Remark~\ref{rem}~(4), so the theorem does not apply directly with $\theta=2$. Nevertheless, it is not difficult to find that the upper bound $u(x)=O(\lvert x\rvert^{-2}\log\lvert x\rvert)$ follows by applying the theorem at an intermediate exponent and using a Stokes kernel estimate to bound the nonlinear correction by $O(\lvert x\rvert^{-2})$.
%\footnote{By Lemma~\ref{lem-K}~(2) below, the linear solution $v=K(f)$ satisfies $\lvert v(x)\rvert\lesssim\lVert f\rVert_{E_3}\langle x\rangle^{-2}\log(2+\lvert x\rvert)$. Thus we have $v\in\dot E_0\cap\dot E_{7\slash4}$ and $\lVert v\rVert_{\dot E_1}\lesssim\lVert f\rVert_{E_3}$. Applying Theorem~3.1 of \cite{BBIS11} with $\theta=0$ and $\theta=7\slash4$ implies $\lvert u(x)\rvert\lesssim\langle x\rangle^{-7\slash4}$, and hence $\lvert (u\otimes u)(x)\rvert\lesssim\langle x\rangle^{-7 \slash 2}$. Then the kernel bound \eqref{est-K} and Proposition~\ref{prop-int} with $\kappa=7\slash2$ give $\lvert K(u\otimes u)(x)\rvert\lesssim\langle x\rangle^{-2}$. The asserted upper bound follows from $u=v-K(u\otimes u)$.} 
Note that this argument alone does not establish the \textit{sharpness} of the bound. In Theorem~\ref{th-optimal}~(2) below, we will construct tensors $f_\varepsilon$ with $\lVert f_\varepsilon\rVert_{E_3}\to0$ as $\varepsilon\to0$ such that the corresponding Stokes velocity field has a nonzero leading term of order $\lvert x\rvert^{-2}\log \lvert x\rvert$ along the ray $x=\lvert x\rvert e_1$. Since the nonlinear correction is only $O(\lvert x\rvert^{-2})$, the Navier--Stokes velocity field has the same leading term along this ray, showing that the logarithmic factor in the upper bound is indeed sharp. Under a smallness condition and additional \textit{structural} assumptions, Decaster and Iftimie \cite{DI17} obtained an asymptotic expansion with a leading term homogeneous of degree $-1$ when the external force is asymptotic to a homogeneous field of degree $-3$. Cannone, Karch, Pilarczyk, and Wu \cite{CKPW22} subsequently obtained related results in pseudomeasure spaces. Recently, Fujii, Tsurumi, and Zhang \cite{FTZpre} obtained polynomial pointwise decay estimates in critical hybrid Besov spaces. However, the latter work did not address the critical case considered here, the optimality of the decay rates, or the issue of asymptotic stability.
\par 
This paper aims to identify the optimal decay rates for sufficiently small $f\in E_\beta$, including the critical case $\beta = 3$, without any additional regularity or cancellation assumptions. Here, for $\beta > 0$ and $X \in \{\BR, \BR^3, \BR^{3 \times 3}\}$, we set
\begin{align}
E_\beta (X) & := \{u \in C (\BR^3; X) \,\colon\, \lVert u \rVert_{E_\beta (X)} < \infty\}, \\
\lVert u \rVert_{E_\beta (X)} & := \sup_{x \in \BR^3} \langle x \rangle^\beta \lvert u (x) \rvert
\end{align}
with $\langle x \rangle := \sqrt{1 + \lvert x \rvert^2}$. We further set
\begin{align}
E_{2, \log} (X) & := \{u \in C (\BR^3; X) \,\colon\, \lVert u \rVert_{E_{2, \log} (X)} < \infty\}, \\
\lVert u \rVert_{E_{2, \log} (X)} & := \sup_{x \in \BR^3} \frac{\langle x \rangle^2}{\log (2 + \lvert x \rvert)} \lvert u (x) \rvert.
\end{align}
We simply write $E_\beta$ and $E_{2, \log}$ instead of $E_\beta (X)$ and $E_{2, \log} (X)$, respectively, whenever there is no confusion. Notice that $\lVert u \rVert_{E_{2, \log}} \le (\log 2)^{- 1} \lVert u \rVert_{E_2}$. We prove that, at $\beta=3$, the factor $\log(2+\lvert x\rvert)$ in the velocity estimate is sharp, even for arbitrarily small $\lVert f\rVert_{E_3}$. \par 
Our main result reads as follows.

\begin{theo}
\label{th-steady}	
Let $\beta \ge 2$. Set 
\begin{equation}
\label{def-X}
X_\beta := \begin{dcases}
E_{\beta - 1}, & \quad 2 \le \beta < 3, \\
E_{2, \log}, & \quad \beta = 3, \\
E_2, & \quad \beta > 3.
\end{dcases}
\end{equation}		
There exist positive constants $\varepsilon_\beta$ and $C_\beta$ such that for every $f \in E_\beta$ satisfying $\lVert f \rVert_{E_\beta} \le \varepsilon_\beta$, equation \eqref{eq-NS-steady} admits a unique solution $(u, \sq) \in X_\beta \times (L_2 (\BR^3) \cap L_{3 \slash 2, \infty} (\BR^3))$ in the class 
\begin{equation}
\label{class}
\Big\{(u, \sq) \in X_\beta \times (L_2 (\BR^3) \cap L_{3 \slash 2, \infty} (\BR^3)) \, \colon \, \lVert u \rVert_{X_\beta} + \lVert \sq \rVert_{L_2 (\BR^3)} + \lVert \sq \rVert_{L_{3 \slash 2, \infty} (\BR^3)} \le C_\beta \lVert f \rVert_{E_\beta} \Big\},
\end{equation}
where $L_{3 \slash 2, \infty} (\BR^3)$ can be replaced by $L_{3 \slash 2} (\BR^3)$ whenever $\beta > 2$. In particular, we have
\begin{equation}
\label{decay}
\lvert u (x) \rvert = 
\begin{dcases}
O (\lvert x \rvert^{- (\beta - 1)}), & \quad 2 \le \beta < 3, \\
O (\lvert x \rvert^{- 2} \log (2 + \lvert x \rvert)), & \quad \beta = 3, \\
O (\lvert x \rvert^{- 2}), & \quad \beta > 3
\end{dcases}
\end{equation}
as $\lvert x \rvert \to \infty$.
\end{theo}

We also prove that the decay rates recorded in Theorem \ref{th-steady} are optimal.
\begin{theo}
\label{th-optimal}
Let $\beta \ge 2$. For every sufficiently small $\varepsilon > 0$, there exists $f_\varepsilon \in E_\beta$ with $\lVert f_\varepsilon \rVert_{E_\beta} \le C_\beta \varepsilon$ such that the corresponding unique small solution supplied by Theorem \ref{th-steady} has the following properties:
\begin{enumerate}
\item If $2 \le \beta < 3$, then the solution $u \in E_{\beta - 1}$ satisfies
\begin{equation}
\limsup_{\lvert x \rvert \to \infty} \, \lvert x \rvert^{\beta - 1} \lvert u (x) \rvert > 0,
\end{equation}
i.e., the decay rate $O (\lvert x \rvert^{- (\beta - 1)})$ cannot be improved uniformly when $2 \le \beta < 3$.
\item If $\beta = 3$, then the solution $u \in E_{2, \log}$ satisfies
\begin{equation}
\limsup_{\lvert x \rvert \to \infty} \, \frac{\lvert x \rvert^2}{\log \lvert x \rvert} \lvert u (x) \rvert > 0,
\end{equation}
i.e., the decay rate $O (\lvert x \rvert^{- 2} \log (2 + \lvert x \rvert))$ cannot be improved uniformly when $\beta = 3$.
\item If $\beta > 3$, then $f_\varepsilon$ may be chosen to be compactly supported and the solution $u\in E_2$ satisfies 
\begin{equation}
\limsup_{\lvert x \rvert \to \infty} \, \lvert x \rvert^2 \lvert u (x) \rvert > 0,
\end{equation}
i.e., the decay rate $O (\lvert x \rvert^{- 2})$ cannot be improved uniformly when $\beta > 3$.
\end{enumerate}
\end{theo}

\begin{rema}
\label{rem}
Let us make some comments on Theorems \ref{th-steady} and \ref{th-optimal}.
\begin{enumerate}
\item For $\beta \ge 2$, it follows from $X_\beta \hookrightarrow E_1 \hookrightarrow L_4 (\BR^3)$ and $E_\beta \hookrightarrow L_2 (\BR^3)$ that $f - u \otimes u \in L_2 (\BR^3)^{3 \times 3}$, and hence Plancherel's theorem yields
\begin{equation}
\lVert \nabla u \rVert_{L_2 (\BR^3)} \le C \Big(\lVert f \rVert_{L_2 (\BR^3)} + \lVert u \otimes u \rVert_{L_2 (\BR^3)} \Big) \le C \Big(\lVert f \rVert_{E_\beta} + \lVert u \rVert_{X_\beta}^2 \Big) < \infty.
\end{equation}
This shows that $\nabla u \in L_2 (\BR^3)^{3 \times 3}$, which implies the finiteness of the Dirichlet integral. Furthermore, we can show the energy \textit{equality}:
\begin{equation}
\label{equality}
\int_{\BR^3} \nabla u (x) \colon \nabla u (x) \d x = - \int_{\BR^3} f (x) \colon \nabla u (x) \d x.
\end{equation}
Indeed, testing equation \eqref{eq-NS-steady} with $u$, we have
\begin{equation}
\label{integral}
\int_{\BR^3} \nabla u (x) \colon \nabla u (x) \d x = - \int_{\BR^3} f (x) \colon \nabla u (x) \d x - \int_{\BR^3} (u \otimes u) (x) \colon \nabla u (x) \d x.
\end{equation}
Since $u \in L_4 (\BR^3)^3$ and $\nabla u \in L_2 (\BR^3)^{3 \times 3}$, we see that the last integral is well-defined by H\"older's inequality. Let $\varphi$ be a smooth cut-off function such that $0 \le \varphi (x) \le 1$, $\varphi (x) = 1$ for $\lvert x \rvert \le 1$, and $\varphi (x) = 0$ for $\lvert x \rvert \ge 2$. Set $\varphi_R (x) := \varphi (x \slash R)$ for $R > 0$. Integration by parts yields
\begin{align}
\bigg\lvert \int_{\BR^3} \varphi_R (x) (u \otimes u) (x) \colon \nabla u (x) \d x \bigg\rvert & = \frac12 \bigg\lvert \int_{\BR^3} \lvert u (x) \rvert^2 u (x) \cdot \nabla \varphi_R (x) \d x \bigg\rvert \\
& \le \frac{C}{R} \int_{R \le \lvert x \rvert \le 2R} \lvert u (x) \rvert^3 \d x \\
& \le C R^{- 1 \slash 4} \lVert u \rVert_{L_4 (\BR^3)}^3 \to 0
\end{align}
as $R \to \infty$. By the dominated convergence theorem, we deduce that the second term on the right-hand side of \eqref{integral} vanishes, which implies \eqref{equality}.
\item Since the pressure belongs to $L_2(\BR^3) \cap L_{3 \slash 2, \infty} (\BR^3)$, its additive constant is uniquely determined. The present assumptions alone do not
in general yield a weighted pointwise estimate for the pressure $\sq$, since the Riesz transforms are not bounded on $L_\infty (\BR^3)$.
Such an estimate requires additional local regularity or cancellation conditions.
\item In the case $\beta = 2$, Theorem \ref{th-steady} recovers the corresponding result of Galdi \cite[Thm.~X.9.1]{Galdi}. However, the optimality assertion in Theorem \ref{th-optimal} (1) was not addressed in \cite{Galdi}. Galdi and Maremonti \cite{GM23} studied the stability of steady flows with a body force of the form $\dv F$. In \cite[Thm.~1]{GM23}, they treated the case $F(x)=O(\lvert x\rvert^{-2})$, corresponding to $\beta=2$ in our notation, with the additional assumption $\dv F(x)=O(\lvert x\rvert^{-3})$. The $O(\lvert x\rvert^{-2})$ bound for the linear Stokes velocity in \cite[eq.~(3.15)]{GM23} appears to require an additional hypothesis. Indeed, for the tensor $F=f_\varepsilon^{(2)}$ defined in \eqref{def-fepsilon} for $\beta=3$, the quantity in \cite[eq.~(2.3)]{GM23} is $O(\varepsilon)$. However, \eqref{est-46} below shows that the corresponding Stokes velocity field has a nonzero $r^{-2}\log r$ term along the ray $x=re_1$.
\item Let $\dot E_\theta$, $\theta\ge0$, be the weighted $L_\infty$-space of measurable scalar-, vector-, or matrix-valued functions $F$ on $\BR^3$ such that
\begin{equation}
\lVert F \rVert_{\dot E_\theta} :=\operatorname*{ess\,sup}_{x \in \BR^3 \setminus \{0\}} \lvert x \rvert^\theta \lvert F (x) \rvert < \infty.
\end{equation}
Set $g = \dv f$. Then the kernel estimates used in Lemma~\ref{lem-K} imply
\begin{equation}
\lVert (-\Delta)^{- 1} g \rVert_{\dot E_1} + \lVert (-\Delta)^{-1} \BP g \rVert_{\dot E_1} \le C_\beta \lVert f \rVert_{E_\beta}.
\end{equation}
Since $\dot E_1\hookrightarrow L_{3,\infty}(\BR^3)$, we see that the hypotheses of \cite[Thms.~2.2 \&~3.1]{BBIS11} are satisfied (after taking $\varepsilon_\beta > 0$ smaller if necessary). Writing
\begin{equation}
\theta_\beta :=
\begin{cases}
\beta - 1, & 2 \le \beta < 3, \\
2, & \beta > 3,
\end{cases}
\end{equation}
Lemma~\ref{lem-K} gives $(-\Delta)^{-1}\BP g=K(f)\in\dot E_{\theta_\beta}$. Consequently, the decay rates \eqref{decay} for $\beta \ne 3$ follow from \cite[Thms.~2.2 \&~3.1]{BBIS11} after identifying their vector force with $g=\dv f$. Replacing Proposition \ref{prop-int} with Proposition \ref{prop-int-homo} in the above argument gives a homogeneous version of Theorem \ref{th-steady} for the case $\beta = 2$ if $X_\beta$ and $E_\beta$ are replaced by $\dot E_1$ and $\dot E_2$, respectively.\footnote{In this case, the pressure is asserted only to belong to $L_{3 \slash 2, \infty} (\BR^3)$ instead of $L_2 (\BR^3) \cap L_{3 \slash 2, \infty} (\BR^3)$, since the homogeneous spaces allow singularities at the origin.} For the compactly supported tensor field used in the proof of Theorem~\ref{th-optimal} (3), we further have $(-\Delta)^{-1} \BP g \in \dot E_0 \cap \dot E_2$. Then the asymptotic expansion in \cite[Thm.~3.1]{BBIS11}, together with the expansion of $K (f)$ as $\lvert x \rvert \to \infty$, yields Theorem~\ref{th-optimal}~(3). However, since elements of $\dot E_2$ and $\dot E_1$ may be singular at the origin, this homogeneous version of the theorem does not assert that the pressure belongs to $L_2$, that the Dirichlet integral is finite, or that the energy equality holds.
\item In \cite[Thm.~2.4]{DI17}, the external force $g$ was assumed to admit a decomposition $g = \phi g_0 + g_1$, where $\phi$ is a radial cut-off function that vanishes near the origin and equals $1$ far from the origin. Here, $g_0$ is homogeneous of degree $-3$ and is locally bounded on $\BR^3 \setminus \{0\}$ and satisfies $\int_{\BS^2} g_0 \d S = 0$, and $\lvert g_1 (x) \rvert \le C (1 + \lvert x \rvert)^{- (\beta + 1)}$ with $2 < \beta < 3$. Under a smallness condition, they proved
\begin{equation}
u (x) = u_0 (x) + O (\lvert x \rvert^{1 - \beta}),
\end{equation}
where $u_0$ is the unique small $(-1)$-homogeneous solution with forcing term $\mathrm{p.v.}(g_0) + (\mathrm{p.v.} \int_{\BR^3} g \d x) \delta_0$. Here, the forcing term is homogeneous of degree $-3$ and $\delta_0$ denotes the Dirac mass at the origin. If $2 < \beta < 3$ and $g = \dv f$ additionally satisfies the required decay and regularity assumptions of their theorem, one may take $g_0 = 0$. Then $\int_{\BR^3} g \d x = 0$, and thus $u_0 = 0$, which yields $u (x) = O(\lvert x \rvert^{1 - \beta})$. Furthermore, under the aforementioned asymptotic decomposition for some $2 < \beta < 3$, their theorem yields a potentially nonzero $(-1)$-homogeneous leading profile. Under these hypotheses, it was proved in \cite[Thm.~2.4]{DI17} that
\begin{equation}
\lim_{r \to \infty} r u (r \omega) = u_0 (\omega),
\end{equation}
where polar coordinates $x = r \omega$ with $r = \lvert x \rvert$ and $\omega \in \BS^2$ have been used. Hence, we see that the decay rate $O(\lvert x\rvert^{- 1})$ is sharp whenever $u_0 \not \equiv 0$.
\item It was proved in \cite[Thm.~3.5]{BBIS11} that the decay rate $\lvert x \rvert^{- 2}$ is sharp for rapidly decaying forces. However, to the best of the author's knowledge, the sharpness results for $2 < \beta \le 3$ under the sole assumption $f \in E_\beta$ are new.
\end{enumerate}
\end{rema}
		
We next focus on the asymptotic stability of solutions $u$ to \eqref{eq-NS-steady} in the case $\beta = 2$. Consider an initial perturbation $a$ of $u$. The non-stationary Navier--Stokes equations read as follows:
\begin{equation}
\label{eq-NS}
\left\{\begin{aligned}
\pd_t v + (v \cdot \nabla) v - \Delta v + \nabla \sp & = \dv f & \quad & \text{in $\BR^3 \times \BR_+$}, \\
\dv v & = 0 & \quad & \text{in $\BR^3 \times \BR_+$}, \\
v (x, 0) & = u (x) + a (x) & \quad & \text{in $\BR^3$}.
\end{aligned}\right.				
\end{equation}
To prove the asymptotic stability of $u$, we introduce the new unknowns $V := V (x, t) = v (x, t) - u (x)$ and $\sP (x, t) := \sp (x, t) - \sq (x)$ and look for sufficient conditions for the global existence of perturbation solutions $(V, \sP)$ to
\begin{equation}
\label{eq-NS-main}
\left\{\begin{aligned}
\pd_t V + (V \cdot \nabla) V + (u \cdot \nabla) V + (V \cdot \nabla) u - \Delta V + \nabla \sP & = 0 & \quad & \text{in $\BR^3 \times \BR_+$}, \\
\dv V & = 0 & \quad & \text{in $\BR^3 \times \BR_+$}, \\
V (x, 0) & = a (x) & \quad & \text{in $\BR^3$}.
\end{aligned}\right.				
\end{equation}		
Using the Helmholtz projection $\BP$, we may rewrite the system in a mild form:
\begin{equation}
\label{eq-NS-mild}
V (x, t) = e^{t \Delta} a - \int_0^t e^{(t- s) \Delta} \BP \dv (V \otimes V) \d s - \int_0^t e^{(t- s) \Delta} \BP \dv \Big[u \otimes V + V \otimes u \Big] \d s,
\end{equation}
where $u$ is regarded as a time-independent vector field. According to Theorem \ref{th-steady} with $\beta = 2$, we have $u \in L_\infty (\BR_+; L_{3, \infty,\sigma} (\BR^3))$ and $\lVert u \rVert_{L_{3, \infty} (\BR^3)} \le A \ll 1$. Indeed, for $\lambda \in (0, \lVert u \rVert_{E_1})$, we see that
\begin{equation}
\{x \in \BR^3 \,\colon\, \lvert u (x) \rvert > \lambda\} \subset \bigg\{x \in \BR^3 \,\colon\, \langle x \rangle < \frac{\lVert u \rVert_{E_1}}{\lambda} \bigg\} \subset \bigg\{x \in \BR^3 \,\colon\, \lvert x \rvert < \frac{\lVert u \rVert_{E_1}}{\lambda} \bigg\},
\end{equation}
and thus
\begin{equation}
\label{est-lorentz}
\mu \{x \in \BR^3 \,\colon\, \lvert u (x) \rvert > \lambda\} \le \frac{4\pi}{3} \bigg(\frac{\lVert u \rVert_{E_1}}{\lambda} \bigg)^3,
\end{equation}
where $\mu$ denotes the Lebesgue measure on $\BR^3$. Namely, we have
\begin{equation}
\lVert u \rVert_{L_{3, \infty} (\BR^3)} = \sup_{\lambda > 0} \lambda \mu \{x \in \BR^3 \,\colon\, \lvert u (x) \rvert > \lambda\}^{1 \slash 3} \le \bigg(\frac{4\pi}{3}\bigg)^{1 \slash 3} \lVert u \rVert_{E_1} \le \bigg(\frac{4\pi}{3}\bigg)^{1 \slash 3} C \lVert f \rVert_{E_2} =: A \ll 1
\end{equation}
provided that $\lVert f \rVert_{E_2} \le \varepsilon \ll 1$. The following corollary is therefore an immediate consequence of a recent result of Bradshaw and Wang \cite[Thms.~1.1 \& 1.2]{BW25}.\footnote{Li, Zhang, and Zhang \cite[Theorem~1.1(ii)]{LZZ23} proved the asymptotic stability of small Landau solutions under small $L_3$ perturbations. Note that the stationary solutions constructed here need not be of Landau form. For a stationary divergence-free background field, Bradshaw and Wang \cite{BW25} require only smallness in $L_{3,\infty}$. Their asymptotic stability theorem also covers small initial perturbations in $L_{3,q}$ for $3<q<\infty$ and in the $L_{3,\infty}$-closure of smooth, compactly supported divergence-free vector fields.}
\begin{corr}
\label{th-stability}
Let $a \in L_{3, q, \sigma} (\BR^3)$ with $3 \le q \le \infty$. The following assertions hold:
\begin{enumerate}
\item If $3 \le q < \infty$, there exist positive constants $\varepsilon$ and $\varepsilon_*$ such that if $\lVert f \rVert_{E_2} \le \varepsilon$ and $\lVert a \rVert_{L_{3, q} (\BR^3)} \le \varepsilon_*$, there exists a unique $V \in C ([0, \infty); L_{3, q, \sigma} (\BR^3))$ that solves \eqref{eq-NS-mild} and satisfies
\begin{equation}
\lVert V \rVert_{L_\infty (\BR_+; L_{3, q} (\BR^3))} \le C \lVert a \rVert_{L_{3, q} (\BR^3)}
\end{equation}
for a universal constant $C$. Furthermore, the velocity field $V$ satisfies
\begin{equation}
\lim_{t \to \infty} \lVert V (\,\cdot\, , t) \rVert_{L_{3, q} (\BR^3)} = 0.
\end{equation}
\item If $q = \infty$, there exist positive constants $\varepsilon$ and $\varepsilon_*$ such that if $\lVert f \rVert_{E_2} \le \varepsilon$ and $\lVert a \rVert_{L_{3, \infty} (\BR^3)} \le \varepsilon_*$, there exists a unique $V \in C ((0, \infty); L_{3, \infty, \sigma} (\BR^3)) \cap C_w ([0, \infty); L_{3, \infty, \sigma} (\BR^3))$\footnote{Here, $C_w ([0, \infty); L_{3, \infty, \sigma} (\BR^3))$ denotes the space of weak-$*$ continuous $L_{3, \infty, \sigma} (\BR^3)$-valued functions on $[0, \infty)$.
} that solves \eqref{eq-NS-mild} and satisfies
\begin{equation}
\lVert V \rVert_{L_\infty (\BR_+; L_{3, \infty} (\BR^3))} \le C \lVert a \rVert_{L_{3, \infty} (\BR^3)}
\end{equation}
for a universal constant $C$. If, in addition, one assumes $a \in \overline{C_{c, \sigma}^\infty (\BR^3)}^{\lVert \,\cdot\, \rVert_{L_{3, \infty} (\BR^3)}}$, then the velocity field $V$ satisfies
\begin{equation}
\lim_{t \to \infty} \lVert V (\,\cdot\, , t) \rVert_{L_{3, \infty} (\BR^3)} = 0.
\end{equation}
\end{enumerate}
\end{corr}

This paper is organized as follows. In the next section, we introduce the basic notation and function spaces used throughout the paper. We also prove an elementary weighted convolution estimate, which plays a crucial role in this paper. In Section \ref{sec-3}, we prove Theorem \ref{th-steady} after preparing preliminary results for the Stokes kernel (cf. Lemma \ref{lem-K}). Finally, Theorem \ref{th-optimal} is proved in Section~\ref{sec-4}.

\section{Preliminaries}
\subsection{Basic notation}
Let $\BR$ and $\BN$ be the sets of all real and natural numbers, respectively. Set $\BN_0 := \BN \cup \{0\}$ and $\BR_+ := (0, \infty)$. For $x \in \BR^3$, set $\langle x \rangle := \sqrt{1 + \lvert x \rvert^2}$. Let $e_1 := (1, 0, 0)$, $e_2 := (0, 1, 0)$, and $e_3 := (0, 0, 1)$. For $3 \times 3$ matrices $L = (L_{j, k})$ and $M = (M_{j, k})$, we write
\begin{equation}
\dv L = \bigg(\sum_{k = 1}^3 \pd_k L_{1, k}, \, \sum_{k = 1}^3 \pd_k L_{2, k}, \, \sum_{k = 1}^3 \pd_k L_{3, k} \bigg), \qquad L \colon M = \sum_{j, k = 1}^3 L_{j, k} M_{j, k},
\end{equation}
where $\pd_k := \pd \slash \pd x_k$. Throughout this paper, $C$ denotes a generic positive constant independent of the quantities under consideration and may change from line to line. A constant depending only on $A,B,\ldots$ is denoted by $C_{A,B,\ldots}$. \par 
For $1 \le p, q \le \infty$, the standard Lebesgue and Lorentz spaces are denoted by $L_p (\BR^3)$ and $L_{p, q} (\BR^3)$, respectively. For a Banach space $X$, its norm is denoted by $\lVert \enskip \cdot \enskip \rVert_X$. In addition, for $m \in \BN$, we write $X^m$ for the $m$-fold product of $X$ with itself and, when no confusion arises, write its norm simply as $\lVert \enskip \cdot \enskip \rVert_X$. We further define the set of all compactly supported smooth and solenoidal vector fields in $\BR^3$ as $C^\infty_{c, \sigma} (\BR^3) := \{u \in C^\infty_c (\BR^3)^3 \,\colon\, \dv u = 0 \enskip \text{in $\BR^3$}\}$, where the set of all smooth functions with compact support in $\BR^3$ is denoted by $C^\infty_c (\BR^3)$. Then $L_{p, \sigma} (\BR^3)$ denotes the completion of $C^\infty_{c, \sigma} (\BR^3)$ in $L_p (\BR^3)^3$, endowed with its natural norm. In addition, for $1 < p < \infty$ and $1 \le q \le \infty$, the solenoidal Lorentz spaces $L_{p, q, \sigma} (\BR^3)$ are defined as $L_{p, q, \sigma} (\BR^3) := (L_{p_0, \sigma} (\BR^3), L_{p_1, \sigma} (\BR^3))_{\theta, q}$ with $1 < p_0 < p < p_1 < \infty$, $1 \slash p = (1 - \theta) \slash p_0 + \theta \slash p_1$, and $0 < \theta < 1$. Here, $(\,\cdot\, , \, \cdot\,)_{\theta, q}$ denotes the real interpolation functor.

\subsection{Elementary estimates}
We start by proving the following proposition, which is elementary but important for our analysis.
\begin{prop}
\label{prop-int}
For $x \in \BR^3$ and $\kappa > 1$ there holds 
\begin{equation}
\int_{\BR^3} \lvert x - y \rvert^{- 2} \langle y \rangle^{- \kappa} \d y \le C_\kappa 
\begin{dcases}
\langle x \rangle^{1 - \kappa}, & \quad 1 < \kappa < 3, \\
\langle x \rangle^{- 2} \log (2 + \lvert x \rvert), & \quad \kappa = 3, \\
\langle x \rangle^{- 2}, & \quad \kappa > 3
\end{dcases}
\end{equation}
with a constant $C_\kappa$ depending only on $\kappa$.
\end{prop}
\begin{proof}
For $\lvert x \rvert \le 2$, we have
\begin{align}
&\int_{\BR^3} \lvert x - y \rvert^{- 2} \langle y \rangle^{- \kappa} \d y \\
& = \int_{\lvert x - y \rvert \le 1} \lvert x - y \rvert^{- 2} \langle y \rangle^{- \kappa} \d y + \int_{\lvert x - y \rvert \ge 1, \, \lvert y \rvert \le 4} \lvert x - y \rvert^{- 2} \langle y \rangle^{- \kappa} \d y + \int_{\lvert x - y \rvert \ge 1, \, \lvert y \rvert \ge 4} \lvert x - y \rvert^{- 2} \langle y \rangle^{- \kappa} \d y.
\end{align}
Making the change of variables $z = x - y$ yields
\begin{equation}
\int_{\lvert x - y \rvert \le 1} \lvert x - y \rvert^{- 2} \langle y \rangle^{- \kappa} \d y \le \int_{\lvert z \rvert \le 1} \lvert z \rvert^{- 2} \d z = 4 \pi.
\end{equation}
We also have
\begin{equation}
\int_{\lvert x - y \rvert \ge 1, \, \lvert y \rvert \le 4} \lvert x - y \rvert^{- 2} \langle y \rangle^{- \kappa} \d y \le \int_{\lvert y \rvert \le 4} \d y = \frac{256 \pi}{3}.
\end{equation}
In the case $\lvert x \rvert \le 2$, $\lvert x - y \rvert \ge 1$, and $\lvert y \rvert \ge 4$, we have $\lvert x - y \rvert \ge \lvert y \rvert \slash 2$, which implies
\begin{equation}
\int_{\lvert x - y \rvert \ge 1, \, \lvert y \rvert \ge 4} \lvert x - y \rvert^{- 2} \langle y \rangle^{- \kappa} \d y \le 4 \int_{\lvert y \rvert \ge 4} \lvert y \rvert^{- 2 - \kappa} \d y = \frac{4^{3 - \kappa} \pi}{\kappa - 1}.
\end{equation}
Hence, we obtain
\begin{equation}
\int_{\BR^3} \lvert x - y \rvert^{- 2} \langle y \rangle^{- \kappa} \d y \le C_\kappa
\end{equation}
for $\lvert x \rvert \le 2$. \par
It remains to consider the case $\lvert x \rvert \ge 2$. In this case, set 
\begin{align}
D_1 & := \{y \in \BR^3 \,\colon\, \lvert y \rvert \le \lvert x \rvert \slash 2 \}, \\
D_2 & := \{y \in \BR^3 \,\colon\, \lvert y \rvert > \lvert x \rvert \slash 2, \enskip \lvert x - y \rvert \le \lvert x \rvert \slash 2\}, \\
D_3 & := \{y \in \BR^3 \,\colon\, \lvert y \rvert > \lvert x \rvert \slash 2, \enskip \lvert x - y \rvert > \lvert x \rvert \slash 2\}.
\end{align}
Note that $\BR^3 = D_1 \cup D_2 \cup D_3$ and that the sets are pairwise disjoint. For $y \in D_1$ we have $\lvert x - y \rvert \ge \lvert x \rvert \slash 2$, and hence there holds
\begin{align}
\int_{D_1} \lvert x - y \rvert^{- 2} \langle y \rangle^{- \kappa} \d y & \le 4 \lvert x \rvert^{- 2} \int_{D_1} \langle y \rangle^{- \kappa} \d y \\
& = 16 \pi \lvert x \rvert^{- 2} \int_0^{\lvert x \rvert \slash 2} \rho^2 (1 + \rho^2)^{- \kappa \slash 2} \d \rho \\
& \le 16 \pi \lvert x \rvert^{- 2} \bigg(\int_0^1 \rho^2 \d \rho + \int_1^{\lvert x \rvert \slash 2} \rho^{2 - \kappa} \d \rho \bigg), 
\end{align}
where we have used polar coordinates $y = \rho \theta$ with $\rho = \lvert y \rvert$ and $\theta \in \BS^2 := \{\theta \in \BR^3 \,\colon\, \lvert \theta \rvert = 1 \}$. We have 
\begin{equation}
\int_0^1 \rho^2 \d \rho = \frac{1}{3} \le 
\begin{dcases}
(\lvert x \rvert \slash 2)^{3 - \kappa}, & \quad 1 < \kappa < 3, \\
\frac1{3 \log 2} \log \lvert x \rvert, & \quad \kappa = 3, \\
1, & \quad \kappa > 3.
\end{dcases}
\end{equation}
In the case $1 < \kappa < 3$, we see 
\begin{equation}
\int_1^{\lvert x \rvert \slash 2} \rho^{2 - \kappa} \d \rho = \frac{(\lvert x \rvert \slash 2)^{3 - \kappa} - 1}{3 - \kappa} \le \frac{\lvert x \rvert^{3 - \kappa}}{2^{3 - \kappa} (3 - \kappa)}.
\end{equation}
In the case $\kappa = 3$, we see 
\begin{equation}
\int_1^{\lvert x \rvert \slash 2} \rho^{- 1} \d \rho = \log (\lvert x \rvert \slash 2) \le \log \lvert x \rvert.
\end{equation}
In the case $\kappa > 3$, we see
\begin{equation}
\int_1^{\lvert x \rvert \slash 2} \rho^{2 - \kappa} \d \rho \le \int_1^\infty \rho^{2 - \kappa} \d \rho = \frac1{\kappa - 3}.
\end{equation}
Thus, we deduce that
\begin{equation}
\label{est-D1}
\int_{D_1} \lvert x - y \rvert^{- 2} \langle y \rangle^{- \kappa} \d y \le
C_\kappa \begin{dcases}
\lvert x \rvert^{1 - \kappa}, & \quad 1 < \kappa < 3, \\
\lvert x \rvert^{- 2} \log \lvert x \rvert, & \quad \kappa = 3, \\
\lvert x \rvert^{- 2}, & \quad \kappa > 3
\end{dcases} 
\end{equation}
for $\lvert x \rvert \ge 2$. \par 
For $y \in D_2$ we have $\langle y \rangle \ge \lvert y \rvert > \lvert x \rvert \slash 2$, which yields $\langle y \rangle^{- \kappa} < 2^\kappa \lvert x \rvert^{- \kappa}$. Making the change of variables $z = x - y$ gives
\begin{equation}
\int_{D_2} \lvert x - y \rvert^{- 2} \langle y \rangle^{- \kappa} \d y < 2^\kappa \lvert x \rvert^{- \kappa} \int_{\lvert z \rvert \le \lvert x \rvert \slash 2} \lvert z \rvert^{- 2} \d z = 2^{\kappa+1} \pi \lvert x \rvert^{1 - \kappa}.
\end{equation}
Noting that
\begin{equation}
\label{est-x}
\lvert x \rvert^{1 - \kappa} \le 
\begin{dcases}
\frac{1}{\log 2} \lvert x \rvert^{- 2} \log \lvert x \rvert, & \quad \kappa = 3, \\
\lvert x \rvert^{- 2}, & \quad \kappa > 3,
\end{dcases}
\end{equation}
we obtain
\begin{equation}
\label{est-D2}
\int_{D_2} \lvert x - y \rvert^{- 2} \langle y \rangle^{- \kappa} \d y <
C_\kappa \begin{dcases}
\lvert x \rvert^{1 - \kappa}, & \quad 1 < \kappa < 3, \\
\lvert x \rvert^{- 2} \log \lvert x \rvert, & \quad \kappa = 3, \\
\lvert x \rvert^{- 2}, & \quad \kappa > 3
\end{dcases} 
\end{equation}
for $\lvert x \rvert \ge 2$. \par 
Estimating the integral over $D_3$ requires a dyadic decomposition. Set
\begin{equation}
D_3^{(0)} := D_3 \cap \{\lvert y \rvert < 2 \lvert x \rvert \}, \qquad D_3^{(n)} := D_3 \cap \{2^n \lvert x \rvert \le \lvert y \rvert < 2^{n + 1} \lvert x \rvert \}, \quad n \ge 1.
\end{equation}
Note that the sets $D^{(N)}_3$, $N \in \BN_0$, are pairwise disjoint. Clearly, there holds $D_3 = \bigcup_{N = 0}^\infty D_3^{(N)}$. 
For $y \in D_3^{(0)}$ we have $\lvert x - y \rvert > \lvert x \rvert \slash 2$ and $\langle y \rangle \ge \lvert y \rvert > \lvert x \rvert \slash 2$, and hence it is easy to observe
\begin{align}
\int_{D_3^{(0)}} \lvert x - y \rvert^{- 2} \langle y \rangle^{- \kappa} \d y & < 2^{2 + \kappa} \lvert x \rvert^{- 2 - \kappa} \int_{D_3^{(0)}} \d y \\
& \le 2^{2 + \kappa} \lvert x \rvert^{- 2 - \kappa} \int_{\lvert y \rvert \le 2 \lvert x \rvert} \d y \\
& = \frac{2^{7 + \kappa} \pi}{3} \lvert x \rvert^{1 - \kappa}.
\end{align}
Likewise, for $y \in D_3^{(n)}$ the inequalities $\lvert x - y \rvert\ge \lvert y \rvert \slash 2$ and $\langle y \rangle \ge \lvert y \rvert$ imply that
\begin{align}
\int_{D_3^{(n)}} \lvert x - y \rvert^{- 2} \langle y \rangle^{- \kappa} \d y & \le 4 \int_{D_3^{(n)}} \lvert y \rvert^{- 2 - \kappa} \d y \\
& \le 4 (2^n \lvert x \rvert)^{- 2 - \kappa} \int_{2^n \lvert x \rvert \le \lvert y \rvert \le 2^{n + 1} \lvert x \rvert} \d y \\
& = 4 (2^n \lvert x \rvert)^{- 2 - \kappa} \cdot \frac{4\pi}{3} \Big((2^{n + 1} \lvert x \rvert)^3 - (2^n \lvert x \rvert)^3 \Big) \\
& = \frac{112 \pi}{3} \cdot 2^{- n (\kappa - 1)} \lvert x \rvert^{1 - \kappa}. 
\end{align}
Thus, we obtain
\begin{align}
\int_{D_3} \lvert x - y \rvert^{- 2} \langle y \rangle^{- \kappa} \d y & = \sum_{N = 0}^\infty \int_{D_3^{(N)}} \lvert x - y \rvert^{- 2} \langle y \rangle^{- \kappa} \d y \\
& \le C_\kappa \lvert x \rvert^{1 - \kappa} \bigg(1 + \sum_{n = 1}^\infty 2^{- n (\kappa - 1)} \bigg) \\
& \le C_\kappa \lvert x \rvert^{1 - \kappa}.
\end{align}
Together with \eqref{est-x}, we deduce that
\begin{equation}
\label{est-D3}
\int_{D_3} \lvert x - y \rvert^{- 2} \langle y \rangle^{- \kappa} \d y <
C_\kappa \begin{dcases}
\lvert x \rvert^{1 - \kappa}, & \quad 1 < \kappa < 3, \\
\lvert x \rvert^{- 2} \log \lvert x \rvert, & \quad \kappa = 3, \\
\lvert x \rvert^{- 2}, & \quad \kappa > 3
\end{dcases} 
\end{equation}
for $\lvert x \rvert \ge 2$. \par 
Since we have $\lvert x \rvert \le \langle x \rangle \le (\sqrt5 \slash 2) \lvert x \rvert$ in the case $\lvert x \rvert \ge 2$, it follows from \eqref{est-D1}, \eqref{est-D2}, and \eqref{est-D3} that
\begin{align}
\int_{\BR^3} \lvert x - y \rvert^{- 2} \langle y \rangle^{- \kappa} \d y & \le
C_\kappa \begin{dcases}
\lvert x \rvert^{1 - \kappa}, & \quad 1 < \kappa < 3, \\
\lvert x \rvert^{- 2} \log \lvert x \rvert, & \quad \kappa = 3, \\
\lvert x \rvert^{- 2}, & \quad \kappa > 3
\end{dcases} \\
& \le C_\kappa 
\begin{dcases}
\langle x \rangle^{1 - \kappa}, & \quad 1 < \kappa < 3, \\
\langle x \rangle^{- 2} \log (2 + \lvert x \rvert), & \quad \kappa = 3, \\
\langle x \rangle^{- 2}, & \quad \kappa > 3
\end{dcases}
\end{align}
for $\lvert x \rvert \ge 2$. The proof is complete.
\end{proof}

As a direct consequence of Proposition \ref{prop-int}, we have the following corollary.
\begin{corr}
\label{cor-int-log}
For $x\in \BR^3$ there holds 
\begin{equation}
\int_{\BR^3} \lvert x - y \rvert^{- 2} \Big(\langle y \rangle^{- 2} \log (2 + \lvert y \rvert) \Big)^2 \d y \le C \langle x \rangle^{- 2}
\end{equation}
with an absolute constant $C$.
\end{corr}

\begin{proof}
For any $0 < \theta < 1$ and $\tau \ge 1$ we have
\begin{equation}
\log \tau = \int_1^\tau \frac{\mathrm{d} \eta}{\eta} \le \int_1^\tau \eta^{\theta - 1} \d \eta \le \frac{\tau^\theta}{\theta}.
\end{equation}
Using this estimate with $\tau = 2 + \langle y \rangle$ and $\theta = 1 \slash 4$, we obtain
\begin{equation}
\Big(\langle y \rangle^{- 2} \log (2 + \lvert y \rvert) \Big)^2 \le \Big(\langle y \rangle^{- 2} \log (2 + \langle y \rangle) \Big)^2 \le C \langle y \rangle^{- 7\slash 2}.
\end{equation}
Thus, using Proposition \ref{prop-int} with $\kappa = 7 \slash 2$ yields the desired result.
\end{proof}

If we replace $\langle y \rangle$ with $\lvert y \rvert$ in Proposition \ref{prop-int}, we need to restrict the range of $\kappa$, but the computation becomes much simpler.
\begin{prop}
\label{prop-int-homo}
For $x \in \BR^3 \setminus \{0\}$ and $1 < \kappa < 3$ there holds
\begin{equation}
\int_{\BR^3} \lvert x - y \rvert^{- 2} \lvert y \rvert^{- \kappa} \d y = \pi^2 \frac{\Gamma (\frac{3 - \kappa}{2}) \Gamma (\frac{\kappa - 1}{2}) }{\Gamma(\frac{\kappa}{2}) \Gamma (2 - \frac{\kappa}{2})} \lvert x \rvert^{1 - \kappa},
\end{equation}
where $\Gamma (\,\cdot\,)$ denotes the gamma function.
\end{prop}

\begin{proof}
By the formula
\begin{equation}
\mathsf{x}^{- a} = \frac{1}{\Gamma (a \slash 2)} \int_0^\infty \tau^{a \slash 2 - 1} e^{- \tau \mathsf{x}^2} \d \tau, \qquad \mathsf{x}, \, a > 0,
\end{equation}
we have
\begin{align}
\lvert x - y \rvert^{- 2} & = \int_0^\infty e^{- \tau' \lvert x - y \rvert^2} \d \tau', \\
\lvert y \rvert^{- \kappa} & = \frac{1}{\Gamma (\kappa \slash 2)} \int_0^\infty \tau^{\kappa \slash 2 - 1} e^{- \tau \lvert y \rvert^2} \d \tau.
\end{align}
We then infer from Tonelli's theorem that
\begin{align}
\int_{\BR^3} \lvert x - y \rvert^{- 2} \lvert y \rvert^{- \kappa} \d y & = \frac{1}{\Gamma (\kappa \slash 2)} \int_0^\infty \int_0^\infty \int_{\BR^3} \tau^{\kappa \slash 2 - 1} e^{- \tau' \lvert x - y \rvert^2 - \tau \lvert y \rvert^2} \d y \d \tau' \d \tau \\
& = \frac{1}{\Gamma (\kappa \slash 2)} \int_0^\infty \int_0^\infty \int_{\BR^3} \tau^{\kappa \slash 2 - 1} e^{- (\tau' + \tau) \left\lvert y - \frac{\tau'}{\tau' + \tau} x \right\rvert^2 - \frac{\tau' \tau}{\tau' + \tau} \lvert x \rvert^2} \d y \d \tau' \d \tau \\
& = \frac{\pi^{3 \slash 2}}{\Gamma (\kappa \slash 2)} \int_0^\infty \int_0^\infty \tau^{\kappa \slash 2 - 1} (\tau' + \tau)^{- 3\slash 2} e^{- \frac{\tau' \tau}{\tau' + \tau} \lvert x \rvert^2} \d \tau' \d \tau,
\end{align}
where we have used the Gaussian integral
\begin{equation}
\int_{\BR^3} e^{- (\tau' + \tau) \left\lvert y - \frac{\tau'}{\tau' + \tau} x \right\rvert^2 } \d y = \pi^{3 \slash 2} (\tau' + \tau)^{- 3 \slash 2}.
\end{equation}
The change of variables $s = \tau' + \tau$ and $s' = \tau' \slash (\tau' + \tau)$ yields
\begin{align}
& \int_0^\infty \int_0^\infty \tau^{\kappa \slash 2 - 1} (\tau' + \tau)^{- 3\slash 2} e^{- \frac{\tau' \tau}{\tau' + \tau} \lvert x \rvert^2} \d \tau' \d \tau \\ 
& = \int_0^1 \int_0^\infty (1 - s')^{\kappa \slash 2 - 1} s^{(\kappa - 3) \slash 2} e^{- s s' (1 - s') \lvert x \rvert^2} \d s \d s' \\
& = \int_0^1 (1 - s')^{\kappa \slash 2 - 1} \cdot \Gamma \bigg(\frac{\kappa - 1}{2}\bigg) \Big(s' (1 - s') \lvert x \rvert^2 \Big)^{- (\kappa - 1) \slash 2} \d s'.
\end{align}
Thus, we deduce that
\begin{align}
\int_{\BR^3} \lvert x - y \rvert^{- 2} \lvert y \rvert^{- \kappa} \d y & = \frac{\pi^{3 \slash 2} \Gamma (\frac{\kappa - 1}{2})}{\Gamma (\frac{\kappa}{2})} \lvert x \rvert^{1 - \kappa} \int_0^1 (s')^{- (\kappa - 1) \slash 2} (1 - s')^{- 1 \slash 2} \d s' \\
& = \frac{\pi^{3 \slash 2} \Gamma (\frac{\kappa - 1}{2})}{\Gamma (\frac{\kappa}{2})} \lvert x \rvert^{1 - \kappa} \cdot B \bigg(\frac{3 - \kappa}{2}, \, \frac12 \bigg),
\end{align}
where $B (\,\cdot\, , \, \cdot\, )$ is the beta function. Since $B (p, q) = \Gamma (p) \Gamma (q) \slash \Gamma (p + q)$ for $p, q > 0$ and $\Gamma (1 \slash 2) = \sqrt \pi$, we arrive at the desired result. The proof is complete.
\end{proof}

\section{Navier--Stokes flow: Proof of Theorem \ref{th-steady}}
\label{sec-3}
For $\beta \ge 2$ and $F = (F_{k, \ell}) \in E_\beta$, we first consider the Stokes equations
\begin{equation}
\label{eq-Stokes}
\left\{\begin{aligned}
- \Delta U + \nabla \Pi & = \dv F & \quad & \text{in $\BR^3$}, \\
\dv U & = 0 & \quad & \text{in $\BR^3$}.
\end{aligned}\right.
\end{equation}
It is well known (cf. \cite[Ch.~IV.2]{Galdi}) that the solution $(U, \Pi)$ is given by
\begin{equation}
\label{def-sol}
\begin{split}
U_j (x) & := \sum_{k, \ell = 1}^3 \int_{\BR^3} K_{k, \ell}^{(j)} (x - y) F_{k, \ell} (y) \d y, \qquad j = 1, 2, 3, \\
\Pi (x) & := \sum_{k, \ell = 1}^3 \int_{\BR^3} \pd_\ell L_k (x - y) F_{k, \ell} (y) \d y
\end{split}
\end{equation}
with 
\begin{equation}
\label{def-K}
\begin{split}
K_{k, \ell}^{(j)} (x) & := \frac{1}{8 \pi } \bigg(- \frac{\delta_{j, k} x_\ell}{\lvert x \rvert^3} + \frac{\delta_{j, \ell} x_k + \delta_{k, \ell} x_j}{\lvert x \rvert^3} - 3 \frac{x_j x_k x_\ell}{\lvert x \rvert^5} \bigg), \qquad j = 1, 2, 3, \\
L_k (x) & := \frac{1}{4 \pi} \cdot \frac{x_k}{\lvert x \rvert^3},
\end{split}
\end{equation}
where $U = (U_1, U_2, U_3)$ and $\delta_{j,k}$ is the Kronecker delta. Note that the formula \eqref{def-sol} is well-defined in the sense of distributions, where the integral appearing in \eqref{def-sol}$_2$ is understood in the following way:
\begin{equation}
\Pi (x) = \frac{1}{3} \mathrm{tr} F (x) + \frac{1}{4 \pi} \sum_{k, \ell = 1}^3 \mathrm{p.v.} \int_{\BR^3} \bigg[\frac{\delta_{k, \ell}}{\lvert x - y \rvert^3} - 3 \frac{(x_k - y_k) (x_\ell - y_\ell)}{\lvert x - y \rvert^5} \bigg] F_{k, \ell} (y) \d y
\end{equation}
for a.e. $x \in \BR^3$. Here, $\mathrm{tr}$ and $\mathrm{p.v.}$ denote the trace of a square matrix and the Cauchy principal value, respectively. The following lemma records properties of $K^{(j)}_{k, \ell}$.
\begin{lemm}
\label{lem-K}
Let $\beta \ge 2$ and $X_\beta$ be defined in \eqref{def-X}. The kernels $K^{(j)}_{k, \ell}$, $j, k, \ell = 1,2, 3$, defined by \eqref{def-K}$_1$, satisfy the following assertions.
\begin{enumerate}
\item For every $\alpha \in \BN^3_0$ there exists a constant $C_\alpha$ depending only on $\alpha$ such that
\begin{equation}
\label{est-K}
\lvert D^\alpha K^{(j)}_{k, \ell} (x) \rvert \le C_\alpha \lvert x \rvert^{- 2 - \lvert \alpha \rvert}, \qquad x \in \BR^3 \setminus \{0\}.
\end{equation}
\item For $F_{k,\ell} \in E_\beta$, $k, \ell = 1,2, 3$, there holds
\begin{equation}
\label{est-K-2}
\lVert K_{k, \ell}^{(j)} * F_{k, \ell} \rVert_{X_\beta} \le C_\beta \lVert F_{k, \ell} \rVert_{E_\beta}
\end{equation}
with a constant $C_\beta $ depending only on $\beta$.
\item For $F_{k,\ell} \in E_\beta$, $k, \ell = 1,2, 3$, the map $x \mapsto (K_{k, \ell}^{(j)} * F_{k, \ell}) (x)$ is bounded and continuous on $\BR^3$.
\item For $F = (F_{k, \ell})$ with $F_{k,\ell} \in E_\beta$, $k, \ell = 1,2, 3$, the pair $(U, \Pi) \in X_\beta \times L_2 (\BR^3)$ defined by \eqref{def-sol} is the unique solution to \eqref{eq-Stokes}.
\end{enumerate}
\end{lemm}

\begin{rema}
\label{rem3.2}
Define the operator $F \mapsto K (F) = ((K (F))_1, (K (F))_2, (K (F))_3)$ by
\begin{equation}
\label{def-KK}
(K (F))_j (x) := \sum_{k, \ell = 1}^3 \int_{\BR^3} K_{k, \ell}^{(j)} (x - y) F_{k, \ell} (y) \d y, \qquad j = 1,2,3.
\end{equation}
Namely, $(K (F))_j (x) = \int_{\BR^3} K^{(j)} (x - y) \colon F (y) \d y$ with $K^{(j)} = (K^{(j)}_{k, \ell})$. To simplify the notation, we often write $K (F) = K * F$ whenever there is no confusion. We also write $K (x) \colon M = (K^{(j)} (x) \colon M)_{j = 1,2,3}$ for $M \in \BR^{3 \times 3}$. By \eqref{def-sol}$_1$, we have $U = K(F)$ and $\dv K (F) = 0$ in the sense of distributions. Since $F \in E_\beta \hookrightarrow L_2(\BR^3)^{3\times3}$, we have $\dv F \in H^{-1} (\BR^3)^3$, where $H^{- 1} (\BR^3)$ denotes the standard $L_2$-based Sobolev
space of order $- 1$. Applying the Helmholtz projection $\BP$, which is bounded on $H^{-1} (\BR^3)^3$, to the first equation of \eqref{eq-Stokes}, we obtain $-\Delta K(F) = \BP\dv F$ in $\CS'(\BR^3)^3$.
\end{rema}

\begin{proof}[Proof of Lemma \ref{lem-K}]
Since the kernels $K^{(j)}_{k, \ell}$ are smooth on $\BR^3 \setminus \{0\}$ and homogeneous of degree $-2$, we have $K_{k, \ell}^{(j)} (\lambda x) = \lambda^{- 2} K_{k, \ell}^{(j)} (x)$ for any $\lambda > 0$. Thus, we have
\begin{equation}
D^\alpha K_{k, \ell}^{(j)} (\lambda x) = \lambda^{- 2 - \lvert \alpha \rvert} D^\alpha K_{k, \ell}^{(j)} (x)
\end{equation}
for every multi-index $\alpha \in \BN^3_0$. Since $D^\alpha K_{k, \ell}^{(j)}$ is continuous on the unit sphere, we see
\begin{equation}
C_\alpha := \max_{\substack{\lvert x \rvert = 1, \\
1 \le j, k, \ell \le 3}} \lvert D^\alpha K_{k, \ell}^{(j)} (x) \rvert < \infty, 
\end{equation}
which yields
\begin{equation}
\lvert D^\alpha K_{k, \ell}^{(j)} (x) \rvert = \lvert x \rvert^{- 2 - \lvert \alpha \rvert} \lvert D^\alpha K^{(j)}_{k, \ell} (\omega) \rvert \le C_\alpha \lvert x \rvert^{- 2- \lvert \alpha \rvert}, \qquad x = r \omega, \enskip r := \lvert x \rvert, \enskip \omega \in \BS^2.
\end{equation}
\par
We next show the second assertion. It follows from \eqref{est-K} and Proposition \ref{prop-int} that
\begin{align}
\lvert (K^{(j)}_{k, \ell} * F_{k, \ell}) (x) \rvert & \le C \int_{\BR^3} \lvert x - y \rvert^{- 2} \lvert F_{k, \ell} (y) \rvert \d y \\
& \le C \lVert F_{k, \ell} \rVert_{E_\beta} \int_{\BR^3} \lvert x - y \rvert^{- 2} \langle y \rangle^{- \beta} \d y \\
& \le C_\beta \lVert F_{k, \ell} \rVert_{E_\beta} J_{\beta} (x),
\end{align}
where we have set
\begin{equation}
\label{def-J}
J_{\nu} (x) := 
\begin{dcases}
\langle x \rangle^{1 - \nu}, & \quad 2 \le \nu < 3, \\
\langle x \rangle^{- 2} \log (2 + \lvert x \rvert), & \quad \nu = 3, \\
\langle x \rangle^{- 2}, & \quad \nu > 3.
\end{dcases} 
\end{equation}
Thus, we have \eqref{est-K-2}. \par 
To show the third assertion, we use \eqref{est-K} to obtain
\begin{align}
\bigg\lvert \int_{\BR^3} K_{k, \ell}^{(j)} (x - y) F_{k, \ell} (y) \d y \bigg\rvert & \le \int_{\BR^3} \Big\lvert K_{k, \ell}^{(j)} (x - y) F_{k, \ell} (y) \Big\rvert \d y \\
& \le C \lVert F_{k, \ell} \rVert_{E_\beta} \int_{\BR^3} \lvert x - y \rvert^{- 2} \langle y \rangle^{- \beta} \d y \\
& \le C_\beta \lVert F_{k, \ell} \rVert_{E_\beta} J_\beta (x),
\end{align}
which implies that the map $x \mapsto (K_{k, \ell}^{(j)} * F_{k, \ell}) (x)$ is bounded on $\BR^3$. To show the continuity assertion, let $\{x_m\}_{m = 1}^\infty \subset \BR^3$ be a convergent sequence such that $x_m \to x_0 \in \BR^3$. Since $\{x_m\}_{m = 1}^\infty \subset \BR^3$ is a bounded sequence, we see
\begin{equation}
M := \max \bigg\{1, \lvert x_0 \rvert, \sup_{m \ge 1} \lvert x_m \rvert \bigg\} < \infty.
\end{equation}
Set $z = x_m - y$ and write
\begin{equation}
\int_{\BR^3} K_{k, \ell}^{(j)} (x_m - y) F_{k, \ell} (y) \d y = \int_{\BR^3} K_{k, \ell}^{(j)} (z) F_{k, \ell} (x_m - z) \d z.
\end{equation}
Since $x_m - z \to x_0 - z$ as $m \to \infty$ and each $F_{k, \ell}$ is continuous, we obtain $F_{k, \ell} (x_m - z) \to F_{k, \ell} (x_0 - z)$ as $m \to \infty$. Hence, for $z \in \BR^3 \setminus \{0\}$, it holds $K_{k, \ell}^{(j)} (z) F_{k, \ell} (x_m - z) \to K_{k, \ell}^{(j)} (z) F_{k, \ell} (x_0 - z)$ as $m \to \infty$. For $z \in \BR^3 \setminus \{0\}$ satisfying $0 < \lvert z \rvert \le 2M$, it follows from \eqref{est-K} that
\begin{equation}
\label{estKF1}
\lvert K^{(j)}_{k, \ell} (z) F_{k, \ell} (x_m - z) \rvert \le C \lvert z \rvert^{- 2} \lVert F_{k, \ell} \rVert_{L_\infty (\BR^3)}.
\end{equation}
In the case $\lvert z \rvert \ge 2 M$, we have $\lvert x_m - z\rvert \ge \lvert z \rvert \slash 2$, which yields $\langle x_m - z \rangle \ge \langle z \rangle \slash 2$ since $M \ge 1$. Then, we see that
\begin{equation}
\label{estKF2}
\lvert K^{(j)}_{k, \ell} (z) F_{k, \ell} (x_m - z) \rvert \le 2^\beta C \lVert F_{k, \ell} \rVert_{E_\beta} \lvert z \rvert^{- 2} \langle z \rangle^{- \beta}
\end{equation}
for all $z$ satisfying $\lvert z \rvert \ge 2M$. By \eqref{estKF1} and \eqref{estKF2}, we deduce that
\begin{equation}
\lvert K^{(j)}_{k, \ell} (z) F_{k, \ell} (x_m - z) \rvert \le C \Big( \lvert z \rvert^{- 2} \lVert F_{k, \ell} \rVert_{L_\infty (\BR^3)} \chi_{0 < \lvert z \rvert \le 2M} + 2^\beta \lVert F_{k, \ell} \rVert_{E_\beta} \lvert z \rvert^{- 2} \langle z \rangle^{- \beta} \chi_{\lvert z \rvert \ge 2M} \Big)
\end{equation}
for all $m \in \BN$, where $\chi_A$ denotes the characteristic function of $A \subset \BR^3$. Since the right-hand side belongs to $L_1 (\BR^3)$, we infer from the dominated convergence theorem that
\begin{align}
\lim_{m \to \infty} \int_{\BR^3} K_{k, \ell}^{(j)} (x_m - y) F_{k, \ell} (y) \d y & = \lim_{m \to \infty} \int_{\BR^3} K_{k, \ell}^{(j)} (z) F_{k, \ell} (x_m - z) \d z \\
& = \int_{\BR^3} \lim_{m \to \infty} K_{k, \ell}^{(j)} (z) F_{k, \ell} (x_m - z) \d z \\
& = \int_{\BR^3} K_{k, \ell}^{(j)} (z) F_{k, \ell} (x_0 - z) \d z \\
& = \int_{\BR^3} K_{k, \ell}^{(j)} (x_0 - y) F_{k, \ell} (y) \d y,
\end{align}
which shows the continuity of the map $x \mapsto (K_{k, \ell}^{(j)} * F_{k, \ell}) (x)$ on $\BR^3$. \par 
Finally, we prove the last assertion. By the second and third assertions, we have $U := K(F) \in X_\beta$. Then Plancherel's theorem gives $\Pi \in L_2 (\BR^3)$ since $E_\beta \hookrightarrow L_2 (\BR^3)$. By the formula \eqref{def-sol}, we see that $(U, \Pi)$ is a solution to \eqref{eq-Stokes}. It remains to prove uniqueness. Let $(U, \Pi)\in X_\beta\times L_2(\BR^3)$ solve \eqref{eq-Stokes} with $F = 0$. Taking the divergence of the first equation of \eqref{eq-Stokes} gives $\Delta \Pi = 0$ in $\CS'(\BR^3)$. By Weyl's lemma, the pressure $\Pi$ is smooth and harmonic. Together with Liouville's theorem and $\Pi \in L_2 (\BR^3)$, we deduce that $\Pi = 0$. Substituting $\Pi = 0$ into the first equation of \eqref{eq-Stokes}, we obtain $\Delta U = 0$. Since $U \in X_\beta \hookrightarrow E_1$, each component of $U$ is bounded and tends to zero at infinity. Hence, Liouville's theorem gives $U = 0$. The proof is complete.
\end{proof}

We next prove the following bilinear estimates.
\begin{lemm}
\label{lem-bilinear}
Let $K$ be the operator defined in \eqref{def-KK}.
Let $1 \le \kappa \le 2$. For $u, v \in E_\kappa$, there holds
\begin{equation}
\lVert K (u \otimes v) \rVert_{E_\kappa} \le C_\kappa \lVert u \rVert_{E_\kappa} \lVert v \rVert_{E_\kappa}.
\end{equation}
For $u, v \in E_{2, \log}$, there also holds
\begin{equation}
\label{est-lem3.2-sharp}
\lVert K (u \otimes v) \rVert_{E_2} \le C \lVert u \rVert_{E_{2,\log}} \lVert v \rVert_{E_{2, \log}}.
\end{equation}
\end{lemm}

\begin{proof}
Note that
\begin{equation}
\lvert u (y) \otimes v (y) \rvert \le \lvert u (y) \rvert \lvert v (y) \rvert \le \lVert u \rVert_{E_\kappa} \lVert v \rVert_{E_\kappa} \langle y \rangle^{- 2\kappa}.
\end{equation}
It then follows from \eqref{est-K} and Proposition \ref{prop-int} that
\begin{align}
\lvert K (u \otimes v) (x) \rvert & \le C \int_{\BR^3} \lvert x - y \rvert^{- 2} \lvert u (y) \rvert \lvert v (y) \rvert \d y \\
& \le C \lVert u \rVert_{E_\kappa} \lVert v \rVert_{E_\kappa} \int_{\BR^3} \lvert x - y \rvert^{- 2} \langle y \rangle^{- 2 \kappa} \d y \\
& \le C_\kappa \lVert u \rVert_{E_\kappa} \lVert v \rVert_{E_\kappa} J_{2 \kappa} (x),
\end{align}
where $J_\nu (x)$ is given by \eqref{def-J}. If $1 \le \kappa < 3 \slash 2$ or $\kappa > 3 \slash 2$, it is easy to observe
\begin{alignat}4
\langle x \rangle^\kappa \lvert K (u \otimes v) (x) \rvert & \le C_\kappa \lVert u \rVert_{E_\kappa} \lVert v \rVert_{E_\kappa} \langle x \rangle^{1 - \kappa} \le C_\kappa \lVert u \rVert_{E_\kappa} \lVert v \rVert_{E_\kappa}, & \qquad 1 & \le \kappa < 3 \slash 2, \\
\langle x \rangle^\kappa \lvert K (u \otimes v) (x) \rvert & \le C_\kappa \lVert u \rVert_{E_\kappa} \lVert v \rVert_{E_\kappa} \langle x \rangle^{\kappa - 2} \le C_\kappa \lVert u \rVert_{E_\kappa} \lVert v \rVert_{E_\kappa}, & \qquad \kappa & > 3 \slash 2.
\end{alignat}
In the case $\kappa = 3 \slash 2$, we use the fact that $\langle x \rangle^{- 1 \slash 2} \log (2 + \lvert x \rvert)$ is uniformly bounded on $\BR^3$ to obtain
\begin{equation}
\langle x \rangle^{3 \slash 2} \lvert K (u \otimes v) (x) \rvert \le C \lVert u \rVert_{E_{3 \slash 2}} \lVert v \rVert_{E_{3 \slash 2}}.
\end{equation}
Hence, we see 
\begin{equation}
\lVert K (u \otimes v) \rVert_{E_\kappa} \le C_\kappa \lVert u \rVert_{E_\kappa} \lVert v \rVert_{E_\kappa}
\end{equation}
for all $1 \le \kappa \le 2$. \par 
The sharper estimate \eqref{est-lem3.2-sharp} follows from
\begin{equation}
\lvert u (y) \otimes v (y) \rvert \le \lvert u (y) \rvert \lvert v (y) \rvert \le \lVert u \rVert_{E_{2,\log}} \lVert v \rVert_{E_{2,\log}} \Big(\langle y \rangle^{- 2} \log (2 + \lvert y \rvert) \Big)^2.
\end{equation}
Combining this estimate with Corollary~\ref{cor-int-log} and the kernel estimate \eqref{est-K}, we obtain
\begin{equation}
\lVert K (u \otimes v) \rVert_{E_2} \le C \lVert u \rVert_{E_{2, \log}} \lVert v \rVert_{E_{2, \log}}.
\end{equation}
The proof is complete.
\end{proof}

We are now in a position to prove Theorem \ref{th-steady}. It is convenient to reformulate \eqref{eq-NS-steady} as
\begin{equation}
\label{eq-NS-steady-reduced}
- \Delta u = \BP \dv (f - u \otimes u)  \quad  \text{in $\BR^3$}
\end{equation}
by means of the Helmholtz projection $\BP$. Recall that $X_\beta$ is defined by \eqref{def-X}.
Clearly, $(X_\beta, \lVert \enskip \cdot \enskip \rVert_{X_\beta})$ is a Banach space.
For $\delta > 0$, define $B_{X_\beta} (\delta)$ by
\begin{align}
B_{X_\beta} (\delta) & := \{u \in X_\beta \,\colon\, \lVert u \rVert_{X_\beta} \le \delta \}. 
\end{align}
Fix $f \in E_\beta$. Let $\Phi_f \colon B_{X_\beta} (\delta) \to X_\beta$ be defined by
\begin{equation}
\Phi_f (U) := K (f - U \otimes U),
\end{equation}
where $K$ is defined by \eqref{def-KK}. Here, $u = \Phi_f (U)$ is a solution to
\begin{equation}
\label{eq-uU}
- \Delta u = \BP \dv (f - U \otimes U) \quad \text{in $\BR^3$}.
\end{equation}
In the following, we show that there exist small positive constants $\delta$ and $\varepsilon$ such that $\Phi_f$ is a contraction on $B_{X_\beta} (\delta)$ provided that $\lVert f \rVert_{E_\beta} \le \varepsilon$. \par 
First, we show that $\Phi_f$ is a mapping from $B_{X_\beta} (\delta)$ into itself. We infer from Lemmas \ref{lem-K} and \ref{lem-bilinear} (see also Remark \ref{rem3.2}) that
\begin{equation}
\label{est-uUU}
\lVert u \rVert_{X_\beta} = \lVert K  (f - U \otimes U) \rVert_{X_\beta} \le C_1 \Big(\lVert f \rVert_{E_\beta} + \lVert U \rVert_{X_\beta}^2 \Big) \le C_1 (\varepsilon + \delta^2)
\end{equation}
with a constant $C_1$. Choosing $\delta$ and $\varepsilon$ such that $C_1 \delta^2 \le \delta \slash 2$ and $C_1 \varepsilon \le \delta \slash 2$, we see that $\Phi_f$ is a mapping from $B_{X_\beta} (\delta)$ into itself.\par 
We next show that $\Phi_f$ is a contraction on $B_{X_\beta} (\delta)$. Let $U^{(\ell)} \in B_{X_\beta} (\delta)$ and $u^{(\ell)} = \Phi_f (U^{(\ell)})$ for $\ell = 1,2$. We see that $\wt u := u^{(1)} - u^{(2)}$ satisfies
\begin{equation}
- \Delta \wt u = \BP \dv \Big[ - U^{(1)} \otimes U^{(1)} + U^{(2)} \otimes U^{(2)} \Big] \qquad \text{in $\BR^3$}.
\end{equation}
Writing
\begin{equation}
U^{(1)} \otimes U^{(1)} - U^{(2)} \otimes U^{(2)} = U^{(1)} \otimes (U^{(1)} - U^{(2)}) + (U^{(1)} - U^{(2)}) \otimes U^{(2)},
\end{equation}
we infer from Lemmas \ref{lem-K} and \ref{lem-bilinear} that
\begin{align}
\lVert \wt u \rVert_{X_\beta} & = \Big\lVert K \Big(- U^{(1)} \otimes U^{(1)} + U^{(2)} \otimes U^{(2)} \Big) \Big \rVert_{X_\beta} \\
& \le C \Big( \lVert U^{(1)} \rVert_{X_\beta} + \lVert U^{(2)} \rVert_{X_\beta} \Big) \lVert U^{(1)} - U^{(2)} \rVert_{X_\beta} \\
& \le C_2 \delta \lVert U^{(1)} - U^{(2)} \rVert_{X_\beta}.
\end{align}
Choosing $\delta > 0$ sufficiently small so that $C_2 \delta \le 1 \slash 2$ (if necessary), we find that $\Phi_f$ is a contraction on $B_{X_\beta} (\delta)$. By the Banach fixed point theorem, there exists a unique fixed point $u = U$ of $\Phi_f$ in $B_{X_\beta} (\delta)$ that solves \eqref{eq-uU}. Note that we infer from \eqref{est-uUU} that
\begin{equation}
\lVert u \rVert_{X_\beta} \le C_1 \lVert f \rVert_{E_\beta} + C_1 \delta \lVert u \rVert_{X_\beta},
\end{equation}
and thus $C_1 \delta \le 1 \slash 2$ yields the estimate $\lVert u \rVert_{X_\beta} \le 2 C_1 \lVert f \rVert_{E_\beta}$.
\par 
For uniqueness, let $(u^{(\ell)},\sq^{(\ell)})$, $\ell=1,2$, be two solutions to \eqref{eq-NS-steady} in the class \eqref{class}. Choose $C_\beta$ large enough for the velocity and pressure estimates in this proof, and then decrease $\varepsilon_\beta$ so that $C_\beta\varepsilon_\beta\le\delta$. Thus $u^{(1)},u^{(2)}\in B_{X_\beta}(\delta)$. Set $\wh \beta = \min (\beta, 4)$. Then $f - u^{(\ell)} \otimes u^{(\ell)} \in E_{\wh \beta}$ and $X_{\wh \beta} = X_\beta$. Hence, Lemma \ref{lem-K}~(4), applied with $\wh \beta$, gives $u^{(\ell)} = \Phi_f (u^{(\ell)})$, $\ell = 1, 2$. 
Consequently,
\begin{equation}
\begin{aligned}
\lVert u^{(1)}-u^{(2)}\rVert_{X_\beta}
&=\lVert\Phi_f(u^{(1)})-\Phi_f(u^{(2)})\rVert_{X_\beta}\\
&\le\frac12
\lVert u^{(1)}-u^{(2)}\rVert_{X_\beta},
\end{aligned}
\end{equation}
and hence $u^{(1)}=u^{(2)}$. \par 
Since $\beta \ge 2$, we see that $X_\beta \hookrightarrow L_4 (\BR^3)$ and $E_\beta \hookrightarrow L_2 (\BR^3)$. Hence, we have $f - u \otimes u \in L_2 (\BR^3)^{3 \times 3}$. Using the formula
\begin{equation}
\sq = (- \Delta)^{- 1} \dv \dv  [- f + u \otimes u],
\end{equation}
we obtain
\begin{align}
\lVert \sq \rVert_{L_2 (\BR^3)} & \le C \lVert f - u \otimes u \rVert_{L_2 (\BR^3)} \\
& \le C \Big( \lVert f \rVert_{L_2 (\BR^3)} + \lVert u \rVert_{L_4 (\BR^3)}^2 \Big) \\
& \le C \Big(\lVert f \rVert_{E_\beta} + \lVert u \rVert_{X_\beta}^2 \Big) \\
& \le C \lVert f \rVert_{E_\beta}.
\end{align}
Furthermore, as in \eqref{est-lorentz}, we have $E_{\beta_0} \hookrightarrow L_{3 \slash \beta_0, \infty} (\BR^3)$ for $0 < \beta_0 \le 3$. Since $f - u \otimes u \in E_2 \hookrightarrow L_{3\slash 2, \infty} (\BR^3)^{3 \times 3}$, the boundedness of the Riesz transforms implies 
\begin{equation}
\lVert \sq \rVert_{L_{3 \slash 2, \infty} (\BR^3)} \le C \lVert f - u \otimes u \rVert_{L_{3 \slash 2, \infty} (\BR^3)} \le C \Big(\lVert f \rVert_{E_\beta} + \lVert u \rVert_{X_\beta}^2 \Big) \le C \lVert f \rVert_{E_\beta}.
\end{equation}
Notice that we can further conclude $\sq \in L_{3 \slash 2} (\BR^3)$ if $\beta > 2$. Indeed, we have 
\begin{equation}
\lvert f (x) - (u \otimes u) (x) \rvert \le C \Big(\lVert f \rVert_{E_\beta} + \lVert u \rVert_{X_\beta}^2 \Big) \langle x \rangle^{- \beta_*}
\end{equation}
with
\begin{equation}
\beta_* := \begin{dcases}
\beta, & \quad 2 < \beta \le 3, \\
\min (\beta, 4), & \quad \beta > 3.
\end{dcases}
\end{equation}
Thus, it holds
\begin{equation}
\lVert f - u \otimes u \rVert_{L_{3 \slash 2} (\BR^3)} \le C \Big(\lVert f \rVert_{E_\beta} + \lVert u \rVert_{X_\beta}^2 \Big) \bigg(\int_{\BR^3} \langle x \rangle^{- (3 \slash 2) \beta_*} \d x \bigg)^{2 \slash 3} \le C \lVert f \rVert_{E_\beta} < \infty.
\end{equation}
Using $L_{3\slash2}(\BR^3)$-boundedness of the Riesz transforms, we deduce that 
\begin{equation}
\lVert \sq \rVert_{L_{3 \slash2} (\BR^3)} \le C \lVert f \rVert_{E_\beta}.
\end{equation}
Since the solution $u$ is unique, we also observe that $\sq$ is unique in $L_2 (\BR^3) \cap L_{3 \slash 2} (\BR^3)$ (or in $L_2 (\BR^3) \cap L_{3 \slash 2, \infty} (\BR^3)$). Indeed, the difference of any two associated pressures is a constant in $L_2(\BR^3)$, and hence it vanishes. The proof of Theorem \ref{th-steady} is complete.

\section{Optimality of the decay rates at spatial infinity}
\label{sec-4}
In this last section, we prove Theorem \ref{th-optimal}. The proofs below for the cases $2 \le \beta < 3$ and $\beta > 3$ are based on the argument of Bjorland, Brandolese, Iftimie, and Schonbek \cite[Sec.~3]{BBIS11}. For the reader's convenience, we provide the details.

\subsection{Case 1: $\boldsymbol{2 \le \beta < 3}$}
Let $\chi_1$ be a smooth function, compactly supported in $\{x \in \BR^3 \,\colon\, 1 < \lvert x \rvert < 2 \}$, such that $0 \le \chi_1 (x) \le 1$ and $(\pd_1 \chi_1, \pd_2 \chi_1) \not\equiv 0$. Set $\psi := \curl (\chi_1 e_3) = (\pd_2 \chi_1, - \pd_1 \chi_1, 0)$. Define
\begin{equation}
\label{eq-4.1}
u^{(1)}_\varepsilon (x) := \varepsilon \sum_{n = 1}^\infty \Lambda_n^{1 - \beta} \psi (\Lambda^{- 1}_n x)
\end{equation}
for $\varepsilon > 0$, where $\Lambda_n := 2^{2 n}$. Since $\psi$ is compactly supported in $\{x \in \BR^3 \,\colon\, 1 < \lvert x \rvert < 2\}$, we have
\begin{equation}
\label{eq-4.2}
\supp (\psi (\Lambda_n^{- 1} \,\cdot\, )) \subset \{\Lambda_n < \lvert x \rvert < 2 \Lambda_n \} =: A_n.
\end{equation}
Since $2 \Lambda_n < \Lambda_{n + 1} = 4 \Lambda_n$, the sets $A_n$ are pairwise disjoint. For each $x \in \BR^3$ there is at most one $n$ such that $\psi (\Lambda_n^{- 1} x) \ne 0$, which implies that the series $\sum_{n = 1}^\infty \Lambda_n^{1 - \beta} \psi (\Lambda^{- 1}_n x)$ converges and we have
\begin{equation}
D^\alpha u^{(1)}_\varepsilon (x) = \varepsilon \sum_{n = 1}^\infty \Lambda_n^{1 - \beta - \lvert \alpha \rvert} (D^\alpha \psi) (\Lambda^{- 1}_n x)
\end{equation}
for every multi-index $\alpha \in \BN_0^3$. Hence, $\dv u^{(1)}_\varepsilon = 0$ and $u^{(1)}_\varepsilon \in C^\infty (\BR^3)^3$. We now set
\begin{equation}
\label{def-fjk}
f_{j, k, \varepsilon}^{(1)} := - \pd_k u_{j, \varepsilon}^{(1)} + u_{j, \varepsilon}^{(1)} u^{(1)}_{k, \varepsilon}
\end{equation}
with $u^{(1)}_\varepsilon := (u^{(1)}_{1, \varepsilon}, u^{(1)}_{2, \varepsilon}, u^{(1)}_{3, \varepsilon})$. It follows from $u^{(1)}_\varepsilon\in C^\infty (\BR^3)^3$ and $\dv u^{(1)}_\varepsilon = 0$ that $f^{(1)}_\varepsilon = (f^{(1)}_{j, k, \varepsilon})$ is a smooth tensor field and it holds
\begin{equation}
(\dv f^{(1)}_\varepsilon)_j = \sum_{k = 1}^3 \pd_k f^{(1)}_{j, k, \varepsilon} = - \Delta u^{(1)}_{j, \varepsilon} + \sum_{k = 1}^3 \pd_k (u_{j, \varepsilon}^{(1)} u_{k, \varepsilon}^{(1)}) = - \Delta u_{j, \varepsilon}^{(1)} + (u^{(1)}_\varepsilon \cdot \nabla) u^{(1)}_{j, \varepsilon}.
\end{equation}
Namely, $(u, \sq) = (u^{(1)}_\varepsilon, 0)$ is a classical solution to \eqref{eq-NS-steady} with $f^{(1)}_\varepsilon$ given by \eqref{def-fjk}. In addition, it is not difficult to identify this solution with the unique small solution supplied by Theorem \ref{th-steady}. \par 
For $x \in A_n$ we have
\begin{equation}
\lvert u^{(1)}_\varepsilon (x) \rvert \le C \varepsilon \Lambda_n^{1 - \beta}, \qquad \lvert \nabla u^{(1)}_\varepsilon (x) \rvert \le C \varepsilon \Lambda_n^{- \beta}.
\end{equation} 
Since $x \in A_n$ implies $ \Lambda_n \le \langle x \rangle \le 4 \Lambda_n$, we obtain
\begin{equation}
\langle x \rangle^\beta \lvert f^{(1)}_\varepsilon (x) \rvert \le C (\varepsilon + \varepsilon^2).
\end{equation}
Since $A_n$, $n \in \BN$, are disjoint, we deduce that
\begin{equation}
\lVert f^{(1)}_\varepsilon \rVert_{E_\beta} \le C (\varepsilon + \varepsilon^2).
\end{equation}
\par 
Next, fix $x_* \in \BR^3$ such that $\psi (x_*) \ne 0$. Set $x_n := \Lambda_n x_*$. It follows from \eqref{eq-4.1} and \eqref{eq-4.2} that
\begin{equation}
u^{(1)}_\varepsilon (x_n) = \varepsilon \Lambda_n^{1 - \beta} \psi (x_*).
\end{equation}
We have
\begin{equation}
\lvert x_n \rvert^{\beta - 1} \lvert u^{(1)}_\varepsilon (x_n) \rvert = \varepsilon \lvert x_* \rvert^{\beta - 1} \lvert \psi (x_*) \rvert > 0
\end{equation}
for every $n \in \BN$, which implies
\begin{equation}
\limsup_{\lvert x \rvert \to \infty} \lvert x \rvert^{\beta - 1} \lvert u^{(1)}_\varepsilon (x) \rvert > 0.
\end{equation}
This proves the desired result.

\subsection{Case 2: $\boldsymbol{\beta = 3}$}
Let $\chi_2$ be a smooth cut-off function such that $\chi_2 (r) = 0$ for $r \le 1$ and $\chi_2 (r) = 1$ for $r \ge 2$. Set
\begin{equation}
\label{def-fepsilon}
f^{(2)}_\varepsilon (x) = \varepsilon \chi_2 (\lvert x \rvert) \lvert x \rvert^{- 3} (e_1 \otimes e_1)
\end{equation}
for $x \in \BR^3 \setminus \{0\}$ and $\varepsilon > 0$. Set $f_\varepsilon^{(2)} (0) := 0$. Clearly, we have $\lVert f^{(2)}_\varepsilon \rVert_{E_3} \le C \varepsilon$. For sufficiently small $\varepsilon>0$, let $u_\varepsilon^{(2)}\in E_{2,\log}$ be the small solution given by Theorem~\ref{th-steady}. To investigate the asymptotic behavior of $u_\varepsilon^{(2)} (x)$ as $\lvert x \rvert \to \infty$, we use the following lemma.
\begin{lemm}
\label{lem-expand}
Let $f^{(2)}_\varepsilon$ and $K$ be defined by \eqref{def-fepsilon} and \eqref{def-KK}, respectively. For $x = r \omega \in \BR^3$ with $r = \lvert x \rvert$ and $\omega \in \BS^2$, it holds
\begin{equation}
(K * f^{(2)}_\varepsilon) (x) = 4 \pi \varepsilon \frac{\log r}{r^2} K (\omega) \colon (e_1 \otimes e_1) + O (\varepsilon r^{- 2})
\end{equation}
as $r \to \infty$, where the expansion is uniform with respect to $\omega$.
\end{lemm}

\begin{proof}
Let $r \ge 8$. Set 
\begin{equation}
\label{def-CD}
\CD_1 := \{y \in \BR^3 \,\colon\, \lvert y \rvert \le 2 \}, \quad \CD_2 := \{y \in \BR^3\,\colon\, 2 \le \lvert y \rvert \le r \slash 2\}, \quad \CD_3 := \{y \in \BR^3 \,\colon\, \lvert y \rvert \ge r \slash 2 \}.
\end{equation}
\par
For $y \in \CD_1$ we have $\lvert x - y \rvert \ge r - \lvert y \rvert \ge r \slash 2$. It follows from \eqref{est-K} that
\begin{equation}
\bigg\lvert \int_{\CD_1} K (x - y) f^{(2)}_\varepsilon (y) \d y \bigg\rvert \le C \varepsilon r^{- 2} \int_{\lvert y \rvert \le 2} \chi_2 (\lvert y \rvert) \lvert y \rvert^{- 3} \d y = O(\varepsilon r^{- 2}),
\end{equation}
since $\chi_2$ vanishes near the origin. \par
For $y \in \CD_2$ we obtain $\chi_2 (\lvert y \rvert) = 1$. We use Taylor's formula to see
\begin{equation}
K (x - y) - K (x) = - \int_0^1 (y \cdot \nabla) K (r \omega - \tau y) \d \tau =: R_K (r, \omega, y).
\end{equation}
Since it holds $\lvert x - \tau y \rvert \ge r - \tau \lvert y \rvert \ge r \slash 2$ for $0 \le \tau \le 1$, we have $\lvert \nabla K (x - \tau y) \rvert \le C r^{- 3}$. Hence, we deduce that
\begin{equation}
\label{est-R}
K (x - y) = K (r \omega) + R_K (r, \omega, y), \qquad \lvert R_K (r, \omega, y) \rvert \le C r^{- 3} \lvert y \rvert,
\end{equation}
which yields
\begin{align}
\int_{\CD_2} K (x - y) f^{(2)}_\varepsilon (y) \d y & = \varepsilon K (r \omega) \colon (e_1 \otimes e_1) \int_{2 \le \lvert y \rvert \le r \slash 2} \lvert y \rvert^{- 3} \d y \\
& \quad + \varepsilon \int_{2 \le \lvert y \rvert \le r \slash 2} R_K (r, \omega, y) \colon (e_1 \otimes e_1) \lvert y \rvert^{- 3} \d y.
\end{align}
For the first term, we can write
\begin{align}
\varepsilon K (r \omega) \colon (e_1 \otimes e_1) \int_{2 \le \lvert y \rvert \le r \slash 2} \lvert y \rvert^{- 3} \d y & = 4 \pi \varepsilon r^{- 2} (\log r - \log 4) K (\omega) \colon (e_1 \otimes e_1) \\
& \quad = 4 \pi \varepsilon \frac{\log r}{r^2} K (\omega) \colon (e_1 \otimes e_1) + O (\varepsilon r^{- 2}),
\end{align}
where we have used $K (r \omega) = r^{- 2} K (\omega)$. For the second term, we have the bound
\begin{align}
\bigg\lvert \varepsilon \int_{2 \le \lvert y \rvert \le r \slash 2} R_K (r, \omega, y) \colon (e_1 \otimes e_1) \lvert y \rvert^{- 3} \d y \bigg\rvert & \le C \varepsilon r^{- 3} \int_{2 \le \lvert y \rvert \le r \slash 2} \lvert y \rvert^{- 2} \d y \\
& = 4 \pi C \varepsilon r^{- 3} (r \slash 2 - 2) \\
& = O (\varepsilon r^{- 2}).
\end{align}
Hence, we have
\begin{equation}
\int_{\CD_2} K (x - y) f^{(2)}_\varepsilon (y) \d y = 4 \pi \varepsilon \frac{\log r}{r^2} K (\omega) \colon (e_1 \otimes e_1) + O (\varepsilon r^{- 2}).
\end{equation}
\par 
For $y \in \CD_3$ we make use of the change of variables $y = r y'$. We infer from $K (r \omega - r y') = r^{- 2} K (\omega - y')$ that
\begin{equation}
\label{int-CD3}
\bigg\lvert \int_{\CD_3} K (x - y) f^{(2)}_\varepsilon (y) \d y \bigg\rvert \le C \varepsilon r^{- 2} \int_{\lvert y' \rvert \ge 1 \slash 2} \lvert \omega - y' \rvert^{- 2} \lvert y' \rvert^{- 3} \d y'.
\end{equation}
We claim that the integral on the right-hand side is finite. Indeed, set
\begin{align}
\CD_3^{(1)} & = \{y' \in \BR^3 \,\colon\, \lvert y' \rvert \ge 1 \slash 2, \enskip \lvert \omega - y' \rvert \le \lvert y' \rvert \slash 2 \}, \\
\CD_3^{(2)} & = \{y' \in \BR^3 \,\colon\, \lvert y' \rvert \ge 1 \slash 2, \enskip \lvert \omega - y' \rvert \ge \lvert y' \rvert \slash 2 \}.
\end{align}
Notice that for $y' \in \CD^{(1)}_3$ we have $\lvert y' \rvert \le \lvert \omega - y' \rvert + \lvert \omega \rvert \le \lvert y' \rvert \slash 2 + 1$, i.e., $\lvert y' \rvert \le 2$, which implies that
\begin{equation}
\CD^{(1)}_3 \subset \{y' \in \BR^3 \,\colon\, 1 \slash 2 \le \lvert y' \rvert \le 2, \enskip \lvert \omega - y' \rvert \le 1 \}.
\end{equation}
It is then straightforward to see
\begin{align}
\int_{\CD_3^{(1)}} \lvert \omega - y' \rvert^{- 2} \lvert y' \rvert^{- 3} \d y' & \le 8 \int_{\lvert \omega - y' \rvert \le 1} \lvert \omega - y' \rvert^{- 2} \d y' = 32 \pi, \\
\int_{\CD_3^{(2)}} \lvert \omega - y' \rvert^{- 2} \lvert y' \rvert^{- 3} \d y' & \le 4 \int_{\lvert y' \rvert \ge 1 \slash 2} \lvert y' \rvert^{- 5} \d y' = 32 \pi.
\end{align}
Thus, we see that the integral on the right-hand side of \eqref{int-CD3} is finite. Consequently, we have
\begin{equation}
\int_{\CD_3} K (x - y) f^{(2)}_\varepsilon (y) \d y = O (\varepsilon r^{- 2}).
\end{equation}
Since the sets $\CD_1$, $\CD_2$, and $\CD_3$ form a decomposition of $\BR^3$ (up to null sets), we obtain
\begin{equation}
\int_{\BR^3} K (x - y) f^{(2)}_\varepsilon (y) \d y = 4 \pi \varepsilon \frac{\log r}{r^2} K (\omega) \colon (e_1 \otimes e_1)+ O (\varepsilon r^{- 2}),
\end{equation}
which is the desired assertion.
\end{proof}

Since $K (e_1) \colon (e_1 \otimes e_1) = - e_1 \slash (4 \pi) \ne 0$, it follows from Lemma \ref{lem-expand} that
\begin{equation}
(K * f^{(2)}_\varepsilon) (r e_1) = - \varepsilon \frac{\log r}{r^2} e_1 + O (\varepsilon r^{- 2}).
\end{equation}
Hence, we have
\begin{equation}
\label{est-46}
\lim_{r\to \infty} \frac{r^2}{\log r} (K * f^{(2)}_\varepsilon) (r e_1) = - \varepsilon e_1 \ne 0.
\end{equation}
\par 
Recall that $u_\varepsilon^{(2)} \in E_{2, \log}$ solves
\begin{equation}
u_\varepsilon^{(2)} = K * f^{(2)}_\varepsilon - K (u_\varepsilon^{(2)} \otimes u_\varepsilon^{(2)})
\end{equation}
and satisfies $\lVert u_\varepsilon^{(2)} \rVert_{E_{2, \log}} \le C \varepsilon$. By \eqref{est-lem3.2-sharp}, we see that
\begin{equation}
\lVert u_\varepsilon^{(2)} - K * f^{(2)}_\varepsilon \rVert_{E_2} = \lVert K (u_\varepsilon^{(2)} \otimes u_\varepsilon^{(2)}) \rVert_{E_2} \le C \lVert u_\varepsilon^{(2)} \rVert_{E_{2, \log}}^2 \le C \varepsilon^2 < \infty,
\end{equation}
which implies
\begin{equation}
\lvert (u_\varepsilon^{(2)} - K * f^{(2)}_\varepsilon) (x) \rvert \le C \varepsilon^2 \langle x \rangle^{- 2},
\end{equation}
i.e., 
\begin{equation}
\bigg\lvert \frac{r^2}{\log r} (u_\varepsilon^{(2)} - K * f^{(2)}_\varepsilon) (r e_1) \bigg\rvert \le \frac{C \varepsilon^2}{\log r} \to 0
\end{equation}
as $r \to \infty$. Together with \eqref{est-46}, we obtain
\begin{equation}
\lim_{r \to \infty} \frac{r^2}{\log r} u_\varepsilon^{(2)} (r e_1) = - \varepsilon e_1 \ne 0.
\end{equation}

\begin{rema}
In the aforementioned argument for the case $\beta = 3$, it is crucial that $K (e_1) \colon (e_1 \otimes e_1)$ does not vanish. Indeed, it is well known that 
\begin{equation}
\label{equiv-matrix}
K (x) \colon M \equiv 0 \quad \Leftrightarrow \quad \exists c \in \BR \enskip \text{s.t.} \enskip M = c \, \mathrm{Id}
\end{equation}
provided that $M \in \BR^{3 \times 3}$ is a constant matrix; see \cite[Sec.~3]{BBIS11} for the case of symmetric matrices. Indeed, taking the Fourier transform yields
\begin{equation}
\CF_x [K \colon M] (\xi) = \frac{i}{\lvert \xi \rvert^2} \bigg(M \xi - \frac{\xi^\top M \xi}{\lvert \xi \rvert^2} \xi \bigg), 
\end{equation}
where $\xi^\top$ denotes the transpose of $\xi \in \BR^3$. Hence, we see that $K (x) \colon M \equiv 0$ if and only if $M \xi$ and $\xi$ are parallel for all $\xi \in \BR^3 \setminus \{0\}$.
\end{rema}

\subsection{Case 3: $\boldsymbol{\beta > 3}$}
Let $\chi_3$ be a smooth function compactly supported in $\{x \in \BR^3 \,\colon \, \lvert x \rvert \le 2\}$ such that $0 \le \chi_3 (x) \le 1$ and $\int_{\BR^3} \chi_3 (x) \d x = 1$. Let $M \in \BR^{3 \times 3} \setminus \BR \, \mathrm{Id}$ be fixed. Set
\begin{equation}
\label{def-f3}
f_\varepsilon^{(3)} (x) = \varepsilon \chi_3 (x) M. 
\end{equation}
It is easy to see that $\lVert f_\varepsilon^{(3)} \rVert_{E_\beta} \le C_{\beta, M} \varepsilon$ for any $\beta > 3$. Taking $\varepsilon > 0$ sufficiently small, we see from the previous section that equation \eqref{eq-NS-steady-reduced} admits a unique solution $u_\varepsilon^{(3)} \in E_2$ satisfying $\lVert u_\varepsilon^{(3)} \rVert_{E_2} \le C_{\beta, M} \varepsilon$. To investigate the asymptotic behavior of $u_\varepsilon^{(3)} (x)$ as $\lvert x \rvert \to \infty$, we use the following lemma.
\begin{lemm}
\label{lem-expand-2}
Let $F \in E_4$ and $K$ be defined by \eqref{def-KK}. For $x = r \omega \in \BR^3$ with $r = \lvert x \rvert$ and $\omega \in \BS^2$, it holds
\begin{equation}
(K * F) (r \omega) = K (r \omega) \colon \int_{\BR^3} F (y) \d y + O (r^{- 3} \log r)
\end{equation}
as $r \to \infty$, where the expansion is uniform with respect to $\omega$.
\end{lemm}
\begin{proof}
Let $r \ge 8$. We have
\begin{equation}
\label{eq-r}
(K * F) (x) - K (x) \colon \int_{\BR^3} F (y) \d y = \int_{\BR^3} \Big(K (x - y) - K (x)\Big) \colon F (y) \d y.
\end{equation}
By \eqref{est-R} we obtain
\begin{equation}
\label{est-r0}
\begin{split}
\bigg\lvert \int_{\lvert y \rvert \le r \slash 2} \Big(K (x - y) - K (x)\Big) \colon F (y) \d y \bigg\rvert & \le C \lVert F \rVert_{E_4} r^{- 3} \int_0^{r \slash 2} \rho^3 \langle \rho \rangle^{- 4} \d \rho \\
& \le C \lVert F \rVert_{E_4} r^{- 3} \log r,
\end{split}
\end{equation}
where polar coordinates $y = \rho \,  \theta$ with $\rho = \lvert y \rvert$ and $\theta \in \BS^2$ have been used.
\par
To estimate the integral over the region $\{y \in \BR^3 \,\colon\, \lvert y \rvert \ge r \slash 2\}$, set
\begin{align}
\mathfrak{D}_1 & := \{y \in \BR^3 \,\colon\, \lvert y \rvert \ge r \slash 2, \enskip \lvert x - y \rvert \le r \slash 2 \}, \\
\mathfrak{D}_2 & := \{y \in \BR^3 \,\colon\, r \slash 2 \le \lvert y \rvert \le 2 r, \enskip \lvert x - y \rvert \ge r \slash 2\}, \\
\mathfrak{D}_3 & := \{y \in \BR^3 \,\colon\, \lvert y \rvert \ge 2 r \}.
\end{align}
Note that $y \in \mathfrak{D}_3$ implies $\lvert x - y \rvert \ge \lvert y \rvert - \lvert x \rvert \ge r$. Thus, $\{y \in \BR^3 \,\colon\, \lvert y \rvert \ge r \slash 2\} = \mathfrak{D}_1 \cup \mathfrak{D}_2 \cup \mathfrak{D}_3$. For $y \in \mathfrak{D}_1$ we have $r \slash 2 \le \lvert y \rvert \le (3 \slash 2) r$, and thus it holds
\begin{equation}
\bigg\lvert \int_{\mathfrak{D}_1} K (x - y) \colon F (y) \d y \bigg\rvert \le C \lVert F \rVert_{E_4} r^{- 4} \int_{\lvert z \rvert \le r \slash 2} \lvert z \rvert^{- 2} \d z \le C \lVert F \rVert_{E_4} r^{- 3}
\end{equation}
after the change of variables $z = x - y$. Likewise, we have
\begin{equation}
\bigg\lvert \int_{\mathfrak{D}_1} K (x) \colon F (y) \d y \bigg\rvert \le \lvert K (x) \rvert \int_{\mathfrak{D}_1} \lvert F (y) \rvert \d y \le C \lVert F \rVert_{E_4} r^{- 3}.
\end{equation}
Hence, we obtain
\begin{equation}
\label{est-r1}
\bigg\lvert \int_{\mathfrak{D}_1} \Big(K (x - y) - K (x) \Big) \colon F (y) \d y \bigg\rvert \le C \lVert F \rVert_{E_4} r^{- 3}.
\end{equation}
On $\mathfrak{D}_2$, we have 
\begin{equation}
\label{est-r2}
\begin{split}
\bigg\lvert \int_{\mathfrak{D}_2} \Big(K (x - y) - K (x) \Big) \colon F (y) \d y \bigg\rvert & \le \int_{\mathfrak{D}_2} \Big(\lvert K (x - y) \rvert + \lvert K (x) \rvert \Big) \lvert F (y) \rvert \d y \\
& \le C \lVert F \rVert_{E_4} r^{- 6} \int_{\mathfrak{D}_2} \d y \\
& \le C \lVert F \rVert_{E_4} r^{- 3}. 
\end{split}
\end{equation}
Finally, for $y \in \mathfrak{D}_3$ we have $\lvert x - y \rvert \ge \lvert y \rvert - \lvert x \rvert \ge \lvert y \rvert \slash 2$, and hence we obtain
\begin{align}
\bigg\lvert \int_{\mathfrak{D}_3} K (x - y) \colon F (y) \d y \bigg\rvert & \le C \lVert F \rVert_{E_4} \int_{2 r}^\infty \rho^{- 4} \d \rho \le C \lVert F \rVert_{E_4} r^{- 3}, \\
 \bigg\lvert \int_{\mathfrak{D}_3} K (x) \colon F (y) \d y \bigg\rvert & \le C \lVert F \rVert_{E_4} r^{- 2} \int_{2 r}^\infty \rho^{- 2} \d \rho \le C \lVert F \rVert_{E_4} r^{- 3},
\end{align}
i.e.,
\begin{equation}
\label{est-r3}
\bigg\lvert \int_{\mathfrak{D}_3} \Big(K (x - y) - K (x) \Big) \colon F (y) \d y \bigg\rvert \le C \lVert F \rVert_{E_4} r^{- 3}.
\end{equation}
Thus, by \eqref{est-r1}, \eqref{est-r2}, and \eqref{est-r3}, we obtain
\begin{equation}
\bigg\lvert \int_{\lvert y \rvert \ge r \slash 2} \Big(K (x - y) - K (x) \Big) \colon F (y) \d y \bigg\rvert \le C \lVert F \rVert_{E_4} r^{- 3}.
\end{equation}
Together with \eqref{eq-r} and \eqref{est-r0}, we arrive at the desired result.
\end{proof}

For $f^{(3)}_\varepsilon$ defined by \eqref{def-f3}, it follows from Lemma \ref{lem-K}~(2) that $\lVert K * f_\varepsilon^{(3)} \rVert_{E_2} \le C_{\beta, M} \varepsilon$. In addition, the normalization of \(\chi_3\) gives
$\int_{\BR^3}f_\varepsilon^{(3)}(x)\,\mathrm{d}x=\varepsilon M$. We also have
\begin{equation}
\bigg\lvert \int_{\BR^3} (u^{(3)}_\varepsilon \otimes u^{(3)}_\varepsilon) (x) \d x \bigg\rvert \le \int_{\BR^3} \lvert u_\varepsilon^{(3)} (x) \rvert^2 \d x \le C \lVert u^{(3)}_\varepsilon \rVert_{E_2}^2 \le C \varepsilon^2.
\end{equation}
Taking $\varepsilon > 0$ sufficiently small, we may assume 
\begin{equation}
N_\varepsilon := \varepsilon M - \int_{\BR^3} (u^{(3)}_\varepsilon \otimes u^{(3)}_\varepsilon) (x) \d x \, \in \, \BR^{3 \times 3} \setminus \BR \, \mathrm{Id}
\end{equation}
since $M$ is not a scalar multiple of the identity matrix. Hence, it follows from \eqref{equiv-matrix} that $K (x) \colon N_\varepsilon$ is not identically zero, i.e., there is some $\omega_0 \in \BS^2$ such that 
\begin{equation}
K (\omega_0) \colon N_\varepsilon \ne 0. 
\end{equation}
We now apply Lemma \ref{lem-expand-2} with $F = f^{(3)}_\varepsilon - u^{(3)}_\varepsilon \otimes u^{(3)}_\varepsilon$ to see
\begin{equation}
u^{(3)}_\varepsilon (r \omega_0) = r^{- 2} K (\omega_0) \colon N_\varepsilon + O (r^{- 3} \log r)
\end{equation}
since $K (r \omega_0) \colon N_\varepsilon = r^{- 2} K (\omega_0) \colon N_\varepsilon$. Multiplying both sides by $r^2$ gives
\begin{equation}
r^2 u^{(3)}_\varepsilon (r \omega_0) = K (\omega_0) \colon N_\varepsilon + O (r^{- 1} \log r) \to K (\omega_0) \colon N_\varepsilon \ne 0
\end{equation}
as $r \to \infty$. This shows that the stronger estimate $\lvert u (x) \rvert = o (\lvert x \rvert^{- 2})$ as $\lvert x \rvert \to \infty$ fails.

\section*{Acknowledgment}
This research was partly supported by JSPS KAKENHI Grant Numbers 21K13826 and 26K17018. \vskip1pc

\section*{Conflict of Interest}
The author declares no conflict of interest. \vskip1pc

\section*{Data Availability}
No datasets were generated or analyzed in this study.

\section*{AI disclosure statement}
During the development and preparation of this work, the author used OpenAI's ChatGPT for exploratory mathematical discussions. Some mathematical statements subsequently proved in this paper were suggested during these discussions. The author independently verified all mathematical arguments, reviewed and edited any AI-assisted material incorporated into the manuscript, and takes full responsibility for all content.

\end{document}